\newif\ifelsevier
\elsevierfalse

\ifelsevier
  \documentclass[preprint,review,12pt,3p]{elsarticle}
\else
  \documentclass[12pt]{article}
  \usepackage[a4paper,hmargin=2.24cm,vmargin=2.5cm]{geometry}
  \usepackage[T1]{fontenc}
  \usepackage{lmodern}
  \usepackage{microtype}
  \usepackage{setspace}
  \usepackage{authblk}
  \usepackage[authoryear,round]{natbib}
\fi

\usepackage[figuresright]{rotating}

\usepackage{url}
\usepackage{multirow}
\usepackage{graphicx}
\usepackage{amssymb}
\usepackage{amsfonts}
\usepackage{amsthm}
\usepackage{mathtools}
\usepackage[table,xcdraw]{xcolor}
\usepackage{lscape}
\usepackage{tabularx}
\usepackage{algorithm}
\usepackage{algpseudocode}
\usepackage{array}
\usepackage{booktabs}
\usepackage{hyperref}
\usepackage{makecell}
\usepackage{placeins}
\usepackage{tikz}
\usetikzlibrary{positioning,arrows.meta,calc,patterns,backgrounds}
\usepackage{amsmath}
\usepackage{lineno}
\floatname{algorithm}{Algorithm}

\theoremstyle{definition}

\theoremstyle{remark}

\newcommand{\Rbar}{\overline{R}}

\newcommand{\epsrc}{\varepsilon_{\mathrm{RC}}}

\ifelsevier
  \journal{Elsevier}
\else
  \hypersetup{colorlinks=true,linkcolor=blue!50!black,citecolor=blue!50!black,urlcolor=blue!50!black}
  
\fi

\newcommand{\papertitle}{Zone-Tariff Multi-Trip Vehicle Routing with a Heterogeneous Fleet and Type-Dependent Access Charges}

\newcommand{\paperabstract}{%
We study a multi-trip vehicle routing problem with a heterogeneous fleet in which transport is priced through the tariffs of logistics service providers. The price of each trip depends on the farthest zone reached, the load band, and the vehicle type, and not on the distance traveled. Each vehicle also pays a type-dependent charge, at most once per day, for every restricted area that it serves, such as a low-emission zone or a congestion cordon. We propose an arc-based formulation and a column-generation method based on a Dantzig--Wolfe reformulation whose columns are complete vehicle-days. The method finds solutions of optimal value in all the instances with 15 customers, and its average gaps are at most 2.0\% with up to 45 customers and 3.9\% with 60. With 45 customers, the arc-based formulation has an average gap of 43.8\% after one hour, and its solutions are 23.1\% more expensive. We also analyze the design of access charges. When electric vans are exempt and few customers are located in the cordon, moderate charges remove most trucks from it. When the demand in the cordon is high, further increases raise the cost and lead to smaller trucks rather than to fewer trucks. Finally, we apply the method to an instance with 60 stores in London, built from real locations, road distances, and published access charges, with constructed demands and tariffs. The gaps are below 2\%, and the results show that a low-emission zone can increase the transport cost even when its charge is never paid, because it changes the vehicles used.}

\newcommand{\paperkeywords}{Multi-trip vehicle routing \sep Heterogeneous fleet \sep Zone-based tariffs \sep Urban access charges \sep Arc-based formulation \sep Column generation \sep Set partitioning}

\begin{document}

\ifelsevier
\else
\title{\papertitle}
\author[1]{Eduardo Salazar-Trevi\~no}
\author[2]{Jos\'e Emmanuel G\'omez-Rocha\thanks{Corresponding author. E-mail addresses: emmanuel.gr@tec.mx (J.E. G\'omez-Rocha), eduardo.salazar.trevino@estudiantat.upc.edu (E. Salazar-Trevi\~no).}}
\affil[1]{Facultat de Matem\`{a}tiques i Estad\'istica, Universitat Polit\`{e}cnica de Catalunya, Barcelona, Spain}
\affil[2]{Tecnol\'ogico de Monterrey, Escuela de Ingenier\'ia y Ciencias, M\'exico}
\date{}
\maketitle

\begin{abstract}
\noindent\paperabstract

\medskip
\noindent\textbf{Keywords:} {\def\sep{\unskip; }\paperkeywords}
\end{abstract}
\fi

\section{Introduction}\label{sec:introduction}

Most vehicle routing models evaluate a distribution plan through the distance traveled or the time spent by the fleet \citep{toth2014vehicle,vidal2020concise}. This cost representation is adequate when the shipper owns and operates the vehicles, but it does not describe how transport services are actually billed in many outsourced distribution systems. Logistics service providers (LSPs) frequently charge shippers through tariff tables that depend on service attributes rather than on the exact length of each tour. In freight forwarding and retail distribution, a common rule prices a trip according to the most distant zone it reaches and the total load it carries, often with volume discounts across load bands \citep{tuma2024optimal,tuma2026capacitated}. Under such a tariff, two trips with very different lengths may cost exactly the same, whereas adding one customer located in a farther zone, or one additional unit of load that crosses a band threshold, may produce a discrete increase in cost.

Urban access policies introduce a second, nonlinear cost component. Many cities regulate the entry of freight vehicles into central areas through time-access restrictions, low-emission zones, and congestion or cordon charges \citep{quak2009delivering,wen2015minimum,bruglieri2025mixed}. When the fee is assessed per vehicle and per day, it creates a coupling across trips: once a vehicle has entered the charging area, any further entry during the same working day is free. Consequently, the charge cannot be attributed to individual trips, and its optimal treatment depends on how trips are grouped into vehicle-days. Moreover, these schemes frequently differentiate vehicles by size or propulsion: low-emission zones may exempt light or electric vans while charging larger trucks, and the same vehicle may pay different fees in different restricted areas \citep{quak2009delivering,bruglieri2025mixed}. The cost of a group of trips therefore also depends on the type of vehicle that performs it.

Multi-trip operations are precisely the setting in which this coupling becomes relevant. Small and medium-sized vehicles operating in urban areas often return to the depot to reload and perform several trips during a single working day \citep{cattaruzza2016vehicle}. The multi-trip vehicle routing problem (MTVRP) therefore involves two interdependent levels of decisions: the composition and sequence of each trip, and the assignment of trips to vehicle-days subject to a working-time limit \citep{taillard1996vehicle,mingozzi2013exact,paradiso2020exact}. In the problem studied here, the first level determines the tariff paid by each trip, while the second determines which vehicle type performs each group of trips and which access charges each vehicle-day incurs.

These features interact in a nontrivial way. The customer set of a trip determines its load band and its farthest tariff zone, while its visiting order determines whether the detour and route-length restrictions are satisfied. The trips assigned to one vehicle-day must fit within the available working time, and their combined exposure to each restricted area determines a single daily charge per area, whose amount depends on the vehicle type. With a heterogeneous fleet, larger vehicles consolidate more demand per trip but may face higher tariffs and access charges, so the choice of vehicle type is part of the trade-off. Since route length is not charged directly, distance-based routing heuristics may produce solutions that are efficient in terms of travel but poor under the tariff, and vice versa. Moreover, the step-wise tariff and the once-per-day charges produce cost functions that are neither additive over arcs nor additive over trips.

This paper studies the resulting zone-tariff multi-trip vehicle routing problem with a heterogeneous fleet and type-dependent access charges. We adopt the perspective of a shipper that uses a dedicated fleet operated by an LSP, plans the trips of each vehicle, and bears the access charges. To the best of our knowledge, zone--load tariffs, detour limits, and access charges shared among the trips of a vehicle-day have not been considered together before. The main contributions of the paper are as follows:
\begin{enumerate}
    \item We introduce a multi-trip routing problem in which the price of each trip depends on its farthest zone, its load band, and the vehicle type, and each vehicle-day pays, at most once, the charge of every restricted area that it serves. Unlike in existing zone-tariff models, the cost also depends on how the trips are grouped into vehicle-days.
    \item We develop a compact arc-based formulation, a typed route-pool formulation, and a Dantzig--Wolfe reformulation whose columns are complete vehicle-days. The charges shared among trips are captured in the pricing problem with one binary variable per area, without enumerating the exposure patterns.
    \item We propose a column-generation method that provides valid lower bounds and integer solutions. Its average gaps are at most 2.0\% with up to 45 customers and 3.9\% with 60 customers, and it finds better solutions than the arc-based formulation in all the instances with 30 and 45 customers.
    \item We derive managerial insights for cities that set access charges. When electric vans are exempt, moderate charges remove most trucks from a cordon with few customers. When the demand in the cordon is high, further increases lead to smaller trucks rather than to fewer trucks.
    \item We show the applicability of the method on an instance with 60 stores in London, built from real locations, road distances, and published access charges. The low-emission zone increases the cost of a fleet with older trucks even though its charge is never paid.
\end{enumerate}

The remainder of the paper is organized as follows. Section~\ref{sec:literature} reviews the related literature. Section~\ref{sec:problem} describes the problem and its route-feasibility conditions. Section~\ref{sec:arc} presents the arc-based formulation. Section~\ref{sec:cg} develops the route-pool and schedule-based formulations, the column-generation procedure, and the recombination step that recovers integer solutions. Section~\ref{sec:results} reports the computational experiments, the managerial insights, and the application to London, and Section~\ref{sec:conclusion} concludes the paper.

\section{Literature review}\label{sec:literature}

This section reviews three research streams related to the problem studied. First, we examine routing problems in which transport cost is determined by tariffs and carrier pricing rules rather than by distance. Second, we discuss routing models that incorporate urban access regulations and congestion or cordon charges. Third, we review multi-trip vehicle routing and the set-partitioning and column-generation methods used to solve it. We conclude by positioning the present study.

\subsection{Tariff-based routing and carrier cost structures}\label{sec:lit-tariff}

A substantial body of work has recognized that outsourced transport is billed through nonlinear cost structures. In the vehicle routing problem with private fleet and common carrier, customers may be served either by the shipper's own vehicles or by an external carrier whose charge depends on the shipment rather than on a route \citep{chu2005heuristic,bolduc2007heuristic,cote2009tabu}. \citet{dabia2019exact} proposed an exact algorithm for a rich variant of this problem, while \citet{stenger2013prize} considered subcontracting costs that are nonlinear in the volume outsourced. In the context of freight forwarding, \citet{krajewska2009transportation} integrated own-fleet routing with several subcontracting types, including payments per tour, flat rates per day, and flow-based charges. More recently, \citet{soleilhac2026vehicle} addressed a distribution problem outsourced to several carriers with limited heterogeneous fleets, combining full-truckload and less-than-truckload services.

Zone-based tariffs constitute a specific class of these cost structures. Tariff zones have long been studied in public transportation, where their design determines the fare paid by passengers \citep{hamacher2004design}. In freight distribution, \citet{ceselli2009column} were among the first to incorporate zone tariffs into a rich vehicle routing problem with a heterogeneous fleet, which they solved through column generation. In their problem, the cost of a route is given by a system of fares that depends on the locations visited, the distance traveled, the load, and the number of stops. \citet{ceschia2011tabu} considered a heterogeneous vehicle routing problem with time windows and carrier-dependent cost functions and developed tabu search techniques. \citet{tordecilla2021agile} proposed a biased-randomized heuristic for an agri-food application in which the cost of a tour depends on the most expensive zone visited, the number of stops, and the load. \citet{khodabandeh2022robinson} described the heuristics used by a freight broker for rich routing problems in which the detour of each route is limited. \citet{tuma2024optimal} described a decision support tool for a do-it-yourself retailer whose LSP bills each tour according to a zone-based tariff with volume discounts; the method relies on a set-partitioning algorithm over a complete set of feasible tours. \citet{tuma2026capacitated} formalized the capacitated vehicle routing problem with a zone tariff, in which the cost of a tour depends on its farthest zone and total load and every tour must satisfy an absolute detour limit, and solved it exactly through Branch-and-Check with a dynamic-programming detour subproblem. \citet{tuma2026matheuristic} extended this line by considering absolute, relative, and total-distance detour limits, proposing an adaptive large neighborhood search matheuristic combined with set partitioning, and analyzing how detour limits should be designed. A different stream treats the zone prices as decisions. In particular, \citet{afsar2021vehicle} determined the price charged in each zone together with the routes, whereas the tariff is given in our problem.

These contributions show that the farthest zone and the load band are the standard drivers of tariff-based costs and that detour limits are necessary to prevent the LSP from executing excessively long tours at a flat price. However, the studies that combine zone tariffs with detour limits treat each tour as an independent shipment priced by the LSP. They do not consider vehicles that perform several trips per day, nor costs that are shared among the trips of the same vehicle. \citet{tuma2026matheuristic} also identify heterogeneous fleets, urban logistics applications, and column generation as promising directions for this class of problems.

\subsection{Urban access regulations and cordon charges}\label{sec:lit-cordon}

Urban access policies have been shown to affect both the cost and the structure of distribution plans. \citet{quak2009delivering} analyzed how time-access regulations and vehicle restrictions influence the financial and environmental performance of retail distribution. \citet{franceschetti2017strategic} studied the strategic composition of a heterogeneous fleet under access restrictions and showed that these restrictions may increase the number of vehicles on the streets. Congestion-charging schemes introduce explicit monetary fees for entering or operating within a central area. \citet{wen2014finding} studied minimum-cost paths in time-varying road networks with a congestion charge, and \citet{wen2015minimum} developed a heuristic for vehicle routing and scheduling with time-dependent speeds in which a fixed charge is applied whenever a vehicle enters the congestion charge zone. In the context of low-emission zones, \citet{bruglieri2025mixed} considered a mixed fleet in which conventional vehicles are either banned from the zone or required to pay a daily toll, whereas electric vehicles are exempt, and proposed a mixed-integer formulation and an adaptive large neighborhood search. \citet{hiermann2019routing} compared several types of city-center fees and access bans for a fleet of conventional, plug-in hybrid, and electric vehicles. In a related problem, \citet{reinhardt2016edge} considered a fixed cost for making a set of edges accessible, which is paid once for the entire fleet rather than by each vehicle.

When the charge is assessed per vehicle and per day, its cost depends on the full set of trips assigned to a vehicle rather than on any individual trip. The closest study in this respect is that of \citet{friedrich2022urban}, who analyzed per-day and per-entrance city tolls in a multi-trip routing problem with a heterogeneous fleet, time windows, and urban consolidation centers. They proposed a mixed-integer formulation and an adaptive large neighborhood search, which was validated on instances with up to 20 customers. Their focus is on transshipment decisions, and trips are not priced through a zone--load tariff. We are not aware of studies that combine shared daily charges with tariff-based trip costs, detour limits, and several restricted areas.

\subsection{Multi-trip vehicle routing and column generation}\label{sec:lit-mtvrp}

The MTVRP generalizes the classical vehicle routing problem by allowing each vehicle to perform several trips within its working day. Early heuristic approaches were proposed by \citet{taillard1996vehicle} and \citet{brandao1997tabu}. Exact methods have relied mainly on set-partitioning reformulations and column generation. \citet{azi2010exact} developed an exact algorithm for a variant with time windows and multiple use of vehicles, \citet{mingozzi2013exact} proposed an exact method for the MTVRP based on set-partitioning-like formulations, and \citet{hernandez2016branch} designed branch-and-price algorithms for the MTVRP with time windows. \citet{paradiso2020exact} introduced an exact solution framework based on column generation, column enumeration, and cutting planes that addresses several MTVRP variants, and \citet{yang2023exact} developed a price-cut-and-enumerate method for the capacitated variant with time windows. \citet{cattaruzza2016vehicle} surveyed the main formulations and solution methods, and \citet{cattaruzza2016multi} studied a variant with release dates.

Heterogeneous fleets have been widely studied in single-trip routing \citep{koc2016thirty}, but fewer studies combine them with multiple trips. \citet{coelho2016ils} proposed an iterated local search for a large-scale distribution problem with docking constraints, and \citet{sahin2022branch} developed a branch-and-price algorithm for a multi-depot problem with time windows, formulated with variables that represent complete workdays. Our schedule-based reformulation also represents complete vehicle-days, but the cost of a column includes both the tariff of its trips and the access charges that they share.

The methodological foundation of these approaches is the Dantzig--Wolfe decomposition \citep{dantzig1960decomposition} and the set-partitioning formulation of routing problems \citep{balinski1964integer,baldacci2008exact}, solved through column generation and, when integrality is required, branch-and-price \citep{barnhart1998branch,desaulniers2005column,lubbecke2005selected}. In vehicle routing, pricing problems are typically formulated as elementary shortest path problems with resource constraints \citep{feillet2004exact}. When trips are short, an alternative is to enumerate feasible trips explicitly and evaluate each one with an exact traveling-salesman oracle such as the Held--Karp dynamic program \citep{held1962dynamic}. Explicit enumeration of feasible tours combined with set partitioning has also been used in tariff-based routing \citep{tuma2024optimal}.

\subsection{Positioning of the present study}\label{sec:positioning}

Table~\ref{tab:literature_positioning} summarizes the position of the present study relative to the most closely related contributions. Zone-tariff routing models capture the nonlinear pricing of trips and the detour limits that accompany it, but treat trips independently. MTVRP models capture the assignment of trips to vehicle-days under working-time limits, but evaluate trips through distance or time. Routing models with access charges represent the fee incurred when entering a restricted area, but not in combination with zone--load tariffs. The present study integrates these three dimensions: trips are priced by a type-dependent zone--load tariff subject to detour and length limits, trips are grouped into vehicle-days of a heterogeneous fleet, and the access charge of each restricted area, which depends on the vehicle type, is shared among the trips of the same vehicle-day.

\begin{table}[htbp]
\centering
\caption{Positioning of the present study within the related literature.}
\label{tab:literature_positioning}
\scriptsize
\setlength{\tabcolsep}{2.5pt}
\renewcommand{\arraystretch}{1.05}
\begin{tabularx}{\textwidth}{
>{\raggedright\arraybackslash}p{2.6cm}
>{\centering\arraybackslash}p{1.65cm}
>{\centering\arraybackslash}p{1.1cm}
>{\centering\arraybackslash}p{1.3cm}
>{\centering\arraybackslash}p{1.2cm}
>{\centering\arraybackslash}p{1.3cm}
>{\raggedright\arraybackslash}X}
\hline
\textbf{Study}
& \makecell{\textbf{Zone--load}\\\textbf{tariff}}
& \makecell{\textbf{Detour}\\\textbf{limits}}
& \makecell{\textbf{Multiple}\\\textbf{trips}}
& \makecell{\textbf{Access}\\\textbf{charge}}
& \makecell{\textbf{Mixed}\\\textbf{fleet}}
& \textbf{Solution approach}\\
\hline
\citet{ceselli2009column}
& Yes & No & -- & No & Yes
& Column generation for a rich problem with a system of fares.\\
\citet{tuma2024optimal}
& Yes & Yes & No & No & Yes
& Tree-based set partitioning over a complete tour set.\\
\citet{tuma2026capacitated}
& Yes & Yes & No & No & No
& Branch-and-Check with a dynamic-programming detour subproblem.\\
\citet{tuma2026matheuristic}
& Yes & Yes & No & No & No
& Adaptive large neighborhood search with sweep construction and set partitioning.\\
\citet{wen2015minimum}
& No & No & -- & Yes & --
& Heuristic for time-dependent routing with a congestion charge.\\
\citet{friedrich2022urban}
& No & No & Yes & Yes & Yes
& Mixed-integer formulation and adaptive large neighborhood search.\\
\citet{bruglieri2025mixed}
& No & No & -- & Yes & Yes
& Mixed-integer formulation and adaptive large neighborhood search.\\
\citet{mingozzi2013exact}
& No & No & Yes & No & No
& Exact algorithm based on set-partitioning-like formulations.\\
\citet{paradiso2020exact}
& No & No & Yes & No & No
& Column generation, column enumeration, and cutting planes.\\
\citet{sahin2022branch}
& No & No & Yes & No & Yes
& Branch-and-price with workday variables.\\
\textbf{Present study}
& \textbf{Yes} & \textbf{Yes} & \textbf{Yes} & \textbf{Yes} & \textbf{Yes}
& \textbf{Arc-based MILP and typed schedule-based column generation with route recombination.}\\
\hline
\multicolumn{7}{l}{\footnotesize -- : not a defining feature of the study.}
\end{tabularx}
\end{table}

\section{Problem description}\label{sec:problem}

We consider a shipper that outsources its deliveries to an LSP under a dedicated service agreement. The LSP provides a given number of vehicle-days of each type, and the shipper plans the trips and their assignment to these vehicles. As in \citet{tuma2026matheuristic}, the shipper designs the trips and pays for each of them according to the zone tariff. In addition, the access charges incurred by the vehicles are passed on to the shipper at cost, once per vehicle and day. Therefore, the shipper benefits from grouping the trips that serve a restricted area in the same vehicle-day. This setting differs from one in which the LSP assigns the trips and absorbs the charges, where the tariffs would be the only cost paid by the shipper.

A heterogeneous fleet of vehicle-days serves a set of customers $I$ from a single distribution center (DC), indexed by node $0$. Every customer must be served exactly once by direct delivery. A vehicle may perform multiple trips during its working day. Each trip is a closed route that leaves the DC, visits its assigned customers, and returns to the DC so that the vehicle can reload before its next trip.

The fleet is described by a set of vehicle types $\Theta$. For each type $\theta\in\Theta$, $m_\theta$ vehicle-days are available, so that the set of vehicle-days is $K=\bigcup_{\theta\in\Theta}K_\theta$ with $|K_\theta|=m_\theta$, and $\theta(k)$ denotes the type of vehicle-day $k$. Type $\theta$ has capacity $Q_\theta$, working-time limit $H_\theta$, average speed $v_\theta$, a set of load bands $B_\theta$ with demand intervals $[q^-_{\theta\ell},q^+_{\theta\ell}]$, and a zone--load tariff $c^\theta_{z\ell}$ for every tariff zone $z\in Z$ and load band $\ell\in B_\theta$. This reflects the common practice of logistics service providers of pricing each trip according to the vehicle class requested.

The service region is partitioned into tariff zones, and each customer $i$ belongs to a zone $f_i$. Zones are ordered so that a higher index corresponds to a farther zone from the DC. The tariff zone of a trip is the maximum tariff zone among its customers, and its load band is determined by its aggregate demand and the bands of the vehicle type that performs it. The trip incurs the corresponding tariff, regardless of its exact length.

In addition, the region contains a set $\mathcal{A}$ of restricted areas, such as low-emission zones and congestion cordons, and $I^{a}\subseteq I$ denotes the customers located in area $a\in\mathcal{A}$. Areas may overlap or be nested; for instance, a central congestion cordon may lie inside a wider low-emission zone, in which case serving a customer of the cordon exposes the vehicle to both areas. A vehicle-day of type $\theta$ that serves at least one customer of $I^{a}$ pays the fixed charge $\tau_{\theta a}\ge0$, and this charge is paid at most once per vehicle-day regardless of how many of its trips serve the area. A value $\tau_{\theta a}=0$ represents an exemption (for instance, of small electric vans), and $\mathcal{A}^{+}_\theta=\{a\in\mathcal{A}:\tau_{\theta a}>0\}$ is the set of areas in which type $\theta$ pays. Access bans are represented by a set $\mathcal{B}\subseteq\Theta\times\mathcal{A}$: if $(\theta,a)\in\mathcal{B}$, vehicles of type $\theta$ may not serve the customers of $I^{a}$ \citep{quak2009delivering,bruglieri2025mixed}.

Let $S\subseteq I$ be the nonempty customer set served by one trip. Define $L(S)$ as the length of its shortest closed tour, and let $r(S)=\max_{i\in S}d_{0i}$ be the radial distance of its farthest customer. The excess route length beyond a direct out-and-back visit to that farthest customer is
\begin{equation}\label{eq:detour}
D(S)=L(S)-2r(S).
\end{equation}
A customer set is feasible as a trip of a vehicle of type $\theta$ if it respects the capacity of that type, the access bans, and the three route-length limits:
\begin{align}
\sum_{i\in S}q_i &\le Q_\theta, \label{eq:route-capacity}\\
S\cap I^{a}&=\emptyset, \qquad (\theta,a)\in\mathcal{B}, \label{eq:route-ban}\\
D(S)&\le \Delta_A\bar d, \label{eq:absolute-detour}\\
D(S)&\le \Delta_R r(S), \label{eq:relative-detour}\\
L(S)&\le \Delta_K\bar d. \label{eq:route-length-limit}
\end{align}
Here, $\bar d=\max_{i\in I}d_{0i}$. Constraint~\eqref{eq:absolute-detour} limits the detour in absolute terms, constraint~\eqref{eq:relative-detour} limits it relative to the radial distance of the farthest customer, and constraint~\eqref{eq:route-length-limit} bounds the total trip length. These three limits depend only on the geometry of the trip and are therefore common to all vehicle types. The closed-tour convention is used consistently: travel time includes both the outbound and return portions, and the detour baseline in~\eqref{eq:detour} is $2r(S)$. The duration of a trip performed by a vehicle of type $\theta$ is its travel time at speed $v_\theta$ plus the service time of its customers, and the trips of a vehicle-day of type $\theta$ must fit within the working-time limit $H_\theta$. Optionally, the number of customers per trip may be limited by a cap $C^{\max}$, in which case $|S|\le C^{\max}$ is added to the feasibility conditions of every type; without it ($C^{\max}=\infty$), trip size is limited only by capacity.

Because route length is not charged directly, it affects the objective only through feasibility. A trip is attractive when it consolidates customers that share the same farthest zone and whose combined demand falls in a favorable load band of the vehicle type that performs it. Detour and length limits prevent the tariff from being exploited through excessively long tours, as is customary in zone-tariff routing \citep{tuma2026capacitated,tuma2026matheuristic}. At the vehicle-day level, the working-time limit determines which trips can be combined, while the access charges reward grouping the trips that serve each area into as few vehicle-days as possible and assigning them to vehicle types with low or no charges. Larger vehicles consolidate more demand per trip but may pay higher tariffs and access charges, so the choice of vehicle type is part of the trade-off. The problem consists of selecting the trips, grouping them into vehicle-days, and assigning each vehicle-day to an available vehicle type so that all customers are served and the total tariff plus access-charge cost is minimized.

Figure~\ref{fig:problem_illustration} illustrates these elements with three vehicle types and two nested areas: a low-emission zone (LEZ) and a congestion cordon (CC) inside it. The small electric van of type $S$ is exempt in both areas, so its first trip $\omega_1$ serves two customers of the cordon at no access cost. The vehicle-day of type $M$ performs two trips that serve the LEZ but not the cordon, and therefore pays $\tau_{M,\mathrm{LEZ}}$ only once. The large truck of type $L$ consolidates a heavier trip outside both areas and pays no access charge. Each trip is priced by the tariff of the vehicle type that performs it, evaluated at the trip's farthest zone and load band.

\begin{figure}[htbp]
\centering
\begin{tikzpicture}[
scale=0.9,
every node/.style={font=\footnotesize},
dc/.style={rectangle, draw=black, fill=black, minimum size=6mm, inner sep=0pt},
cust/.style={circle, draw=black, fill=white, minimum size=4.4mm, inner sep=0pt},
custlez/.style={circle, draw=violet!80!black, fill=violet!12, minimum size=4.4mm, inner sep=0pt, line width=0.9pt},
custcc/.style={circle, draw=red!70!black, fill=red!20, minimum size=4.4mm, inner sep=0pt, line width=0.9pt},
vS/.style={-{Stealth[length=2.2mm]}, thick, green!50!black},
vSd/.style={-{Stealth[length=2.2mm]}, thick, dashed, green!50!black},
vM/.style={-{Stealth[length=2.2mm]}, thick, blue!75!black},
vMd/.style={-{Stealth[length=2.2mm]}, thick, dashed, blue!75!black},
vL/.style={-{Stealth[length=2.2mm]}, thick, orange!85!black},
ring/.style={draw=gray!70, dashed, thin}
]

\begin{scope}
\clip (-0.6,-0.6) rectangle (9.0,7.6);
\fill[gray!3] (0,0) circle (12);
\fill[gray!7] (0,0) circle (7.65);
\fill[gray!11] (0,0) circle (5.85);
\fill[gray!16] (0,0) circle (3.15);
\draw[ring] (0,0) circle (3.15);
\draw[ring] (0,0) circle (5.85);
\draw[ring] (0,0) circle (7.65);
\end{scope}
\draw[gray!60] (-0.6,-0.6) rectangle (9.0,7.6);
\node[gray!60!black] at (1.6,-0.9) {Zone 1};
\node[gray!60!black] at (4.5,-0.9) {Zone 2};
\node[gray!60!black] at (6.75,-0.9) {Zone 3};
\node[gray!60!black] at (8.35,-0.9) {Zone 4};

\fill[violet!6] (4.9,4.5) circle (2.2);
\draw[violet!80!black, thick, dashed] (4.9,4.5) circle (2.2);
\fill[pattern=north east lines, pattern color=red!40] (4.9,4.5) circle (0.9);
\draw[red!70!black, thick, densely dotted] (4.9,4.5) circle (0.9);
\node[violet!80!black] at (7.35,6.55) {LEZ};
\draw[violet!80!black, thin] (7.05,6.4) -- (6.45,6.05);
\node[red!70!black] at (6.15,7.2) {CC};
\draw[red!70!black, thin] (5.95,7.0) -- (5.35,5.3);

\node[dc, label={[font=\footnotesize]below left:DC}] (dc) at (0,0) {};

\node[custcc] (A) at (4.6,4.9) {};
\node[custcc] (B) at (5.3,4.3) {};
\node[custlez] (C) at (3.3,3.3) {};
\node[custlez] (D) at (6.6,3.5) {};
\node[cust] (F) at (2.0,1.4) {};
\node[cust] (G) at (2.8,0.6) {};
\node[cust] (H) at (7.9,1.4) {};
\node[cust] (I) at (1.6,3.4) {};
\node[cust] (J) at (2.2,6.6) {};
\node[cust] (K) at (0.8,5.2) {};

\draw[vS] (dc) to[bend left=6] (A);
\draw[vS] (A) -- (B);
\draw[vS] (B) to[bend left=8] (dc);
\draw[vSd] (dc) -- (F);
\draw[vSd] (F) -- (G);
\draw[vSd] (G) -- (dc);

\draw[vM] (dc) -- (I);
\draw[vM] (I) -- (C);
\draw[vM] (C) to[bend left=10] (dc);
\draw[vMd] (dc) to[bend right=4] (H);
\draw[vMd] (H) -- (D);
\draw[vMd] (D) to[bend left=4] (dc);

\draw[vL] (dc) to[bend left=10] (K);
\draw[vL] (K) -- (J);
\draw[vL] (J) to[bend left=12] (dc);

\node[green!50!black] at (3.15,4.35) {$\omega_1$};
\node[green!50!black] at (2.45,0.15) {$\omega_2$};
\node[blue!75!black] at (2.45,3.7) {$\omega_3$};
\node[blue!75!black] at (5.6,1.45) {$\omega_4$};
\node[orange!85!black] at (0.75,6.05) {$\omega_5$};

\begin{scope}[shift={(10.0,4.3)}]
\node[anchor=south, align=center] at (1.6,1.55) {Access charges $\tau_{\theta a}$};
\node at (1.0,1.25) {LEZ};
\node at (2.4,1.25) {CC};
\node[anchor=east] at (0.3,0.75) {$\theta=S$};
\node[anchor=east] at (0.3,0.25) {$\theta=M$};
\node[anchor=east] at (0.3,-0.25) {$\theta=L$};
\fill[blue!20] (0.3,0) rectangle (1.7,0.5);
\draw[step=0.5, gray!70, xstep=1.4, shift={(0.3,-0.5)}] (0,0) grid (2.8,1.5);
\draw[thick] (0.3,-0.5) rectangle (3.1,1.0);
\node at (1.0,0.75) {$0$};
\node at (2.4,0.75) {$0$};
\node at (1.0,0.25) {$\tau_{M,\mathrm{LEZ}}$};
\node at (2.4,0.25) {$\tau_{M,\mathrm{CC}}$};
\node at (1.0,-0.25) {$\tau_{L,\mathrm{LEZ}}$};
\node at (2.4,-0.25) {$\tau_{L,\mathrm{CC}}$};
\end{scope}

\node[anchor=north west, align=left, text width=5.2cm] at (9.55,3.25) {%
Trip tariff of type $\theta$:\\
$h^\theta_\omega=c^\theta_{z_\omega\ell_\theta(\omega)}$, with farthest zones\\
$z_{\omega_1}=3$, $z_{\omega_2}=1$, $z_{\omega_3}=2$,\\
$z_{\omega_4}=4$, $z_{\omega_5}=3$\\[4pt]
\textcolor{green!50!black}{Vehicle-day of type $S$:}\\
\quad $h^S_{\omega_1}+h^S_{\omega_2}$\\[2pt]
\textcolor{blue!75!black}{Vehicle-day of type $M$:}\\
\quad $h^M_{\omega_3}+h^M_{\omega_4}+\tau_{M,\mathrm{LEZ}}$\\[2pt]
\textcolor{orange!85!black}{Vehicle-day of type $L$:}\\
\quad $h^L_{\omega_5}$};

\end{tikzpicture}
\caption{Heterogeneous zone-tariff multi-trip problem with type-dependent access charges. The DC (black square) is surrounded by tariff zones (shaded rings), the LEZ (dashed circle), and the nested congestion cordon (hatched circle); red and violet customers lie in the cordon and in the LEZ only, respectively. Arc colors indicate vehicle types $S$, $M$, and $L$ (solid and dashed for first and second trips). Only the highlighted access charge is paid.}
\label{fig:problem_illustration}
\end{figure}

Table~\ref{tab:notation} collects the principal sets, parameters, and derived quantities used in the formulations.

\begin{table}[htbp]
\centering
\caption{Sets, parameters, and derived quantities.}\label{tab:notation}
\footnotesize
\begin{tabularx}{\textwidth}{>{\raggedright\arraybackslash}p{3.1cm}X}
\toprule
Symbol & Definition\\
\midrule
$I$ & Set of customers; $N=\{0\}\cup I$ is the node set, with DC $0$.\\
$\Theta$, $m_\theta$ & Set of vehicle types and number of vehicle-days of type $\theta$.\\
$K$, $K_\theta$, $\theta(k)$ & Set of vehicle-days, vehicle-days of type $\theta$, and type of vehicle-day $k$.\\
$R_k=\{1,\ldots,\Rbar_{\theta(k)}\}$ & Set of trip slots of vehicle-day $k$.\\
$Z$, $B_\theta$ & Set of tariff zones and set of load bands of type $\theta$.\\
$q_i,\sigma_i$ & Demand and service time of customer $i$.\\
$f_i$ & Tariff zone of customer $i$.\\
$d_{ij}$ & Travel distance from node $i$ to $j$.\\
$Q_\theta,H_\theta,v_\theta$ & Capacity, working-time limit, and average speed of type $\theta$.\\
$c^\theta_{z\ell}$ & Per-trip tariff of type $\theta$ for zone $z$ and load band $\ell$.\\
$[q_{\theta\ell}^-,q_{\theta\ell}^+]$ & Demand interval associated with load band $\ell$ of type $\theta$.\\
$\mathcal{A}$, $I^{a}$ & Set of restricted areas and customers located in area $a$.\\
$\tau_{\theta a}$, $\mathcal{A}^{+}_\theta$ & Charge of area $a$ per exposed vehicle-day of type $\theta$, and areas with $\tau_{\theta a}>0$.\\
$\mathcal{B}$ & Set of banned type--area pairs.\\
$\Delta_A,\Delta_R,\Delta_K$ & Absolute detour, relative detour, and total route-length parameters.\\
$\bar d$ & Maximum DC-to-customer distance, $\max_{i\in I}d_{0i}$.\\
$L(S),r(S),D(S)$ & Shortest closed-tour length, farthest radial distance, and excess length for customer set $S$.\\
$t^\theta_\omega,z_\omega,h^\theta_\omega,e_{\omega a}$ & Duration and tariff of route $\omega$ for type $\theta$, maximum tariff zone, and exposure of route $\omega$ to area $a$.\\
$\bar C_\theta$ & Upper bound on customers per trip of type $\theta$, $\min\{\lfloor Q_\theta/\min_i q_i\rfloor,\,C^{\max}\}$, where $C^{\max}$ is an optional cap on trip size ($C^{\max}=\infty$ if no cap is imposed).\\
$\Omega,\Omega_\theta,\Pi_\theta$ & Complete feasible-route pool, routes feasible for type $\theta$, and feasible vehicle-day schedules of type $\theta$.\\
\bottomrule
\end{tabularx}
\end{table}

\section{Arc-based formulation}\label{sec:arc}

The arc-based formulation (Arc-MILP) explicitly represents each trip by its selected customers and directed arcs. Trips are indexed by a vehicle-day $k\in K$ and a trip slot $r\in R_k$, where the number of trip slots $\Rbar_\theta$ of each type is chosen safely. For each customer and type define the singleton lower-bound duration $s_{i\theta}^0=2d_{0i}/v_\theta+\sigma_i$. If these values are sorted as $s^0_{(1)\theta}\le s^0_{(2)\theta}\le\cdots$, then
\begin{equation}\label{eq:rbar}
\Rbar_\theta=\max\left\{r:\sum_{j=1}^{r}s^0_{(j)\theta}\le H_\theta\right\}
\end{equation}
is a valid upper bound on the number of trips that a vehicle of type $\theta$ can execute in a day, since every trip lasts at least as long as the shortest out-and-back visit to one of its customers.

\subsection{Decision variables and objective}\label{sec:arc-objective}

For vehicle-day $k$ and trip slot $r\in R_k$, let $a_k$ indicate whether the vehicle-day is active, $c_{ka}$ indicate whether it pays the charge of area $a\in\mathcal{A}^{+}_{\theta(k)}$, and $u_{kr}$ indicate whether the trip slot is used. Let $y_{ikr}$ indicate the assignment of customer $i$ to trip $(k,r)$, and let $x_{ijkr}$ indicate the traversal of directed arc $(i,j)$ by that trip. A nonnegative flow variable $F_{ijkr}$ enforces connectivity. Binary variable $p_{ikr}$ selects the farthest customer, and $\rho_{kr}$ records that customer's radial distance. Finally, $\lambda_{z\ell kr}$ selects tariff cell $(z,\ell)$, with $\ell\in B_{\theta(k)}$, for the trip.

Define trip load and route length by
\begin{equation}
Q_{kr}=\sum_{i\in I}q_i y_{ikr},\qquad
L_{kr}=\sum_{i\in N}\sum_{\substack{j\in N\\j\ne i}}d_{ij}x_{ijkr}.
\end{equation}
The objective minimizes the type-dependent trip tariffs plus the access charges paid by the vehicle-days:
\begin{equation}\label{eq:arcobj}
\min\quad \sum_{k\in K}\sum_{r\in R_k}\sum_{z\in Z}\sum_{\ell\in B_{\theta(k)}}c^{\theta(k)}_{z\ell}\lambda_{z\ell kr}
+\sum_{k\in K}\sum_{a\in\mathcal{A}^{+}_{\theta(k)}}\tau_{\theta(k)a}\,c_{ka}.
\end{equation}

\subsection{Coverage, activation, and symmetry}\label{sec:arc-coverage}

Every customer is served exactly once:
\begin{equation}\label{eq:coverage}
\sum_{k\in K}\sum_{r\in R_k}y_{ikr}=1,\qquad i\in I.
\end{equation}
With $Q_{\max}=\max_{\theta\in\Theta}Q_\theta$, a valid lower bound on the number of trips is
\begin{equation}\label{eq:trip-lb}
\sum_{k\in K}\sum_{r\in R_k}u_{kr}\ge \left\lceil\frac{\sum_{i\in I}q_i}{Q_{\max}}\right\rceil.
\end{equation}
Vehicle-day and trip-slot activation are linked and ordered as follows:
\begin{align}
a_k&=u_{k1}, &&k\in K, \label{eq:activation}\\
u_{kr}&\ge u_{k,r+1}, &&k\in K,\ r<\Rbar_{\theta(k)}, \label{eq:slot-order}\\
\sum_{i\in I}y_{ikr}&\ge \sum_{i\in I}y_{i,k,r+1}, &&k\in K,\ r<\Rbar_{\theta(k)}, \label{eq:slot-size}\\
a_k&\ge a_{k+1}, &&k,k+1\in K_\theta,\ \theta\in\Theta, \label{eq:vehicle-order}\\
\sum_{i\in I}\sum_{r\in R_k}y_{ikr}&\ge\sum_{i\in I}\sum_{r\in R_{k+1}}y_{i,k+1,r}, &&k,k+1\in K_\theta,\ \theta\in\Theta. \label{eq:vehicle-size}
\end{align}
Constraints~\eqref{eq:slot-order} and~\eqref{eq:slot-size} order the trips within a vehicle-day, while constraints~\eqref{eq:vehicle-order} and~\eqref{eq:vehicle-size} break symmetry among consecutive vehicle-days of the same type, which are the only identical ones.

\subsection{Routing and connectivity}\label{sec:arc-routing}

Each active trip leaves and returns to the DC exactly once, and each assigned customer has one entering and one leaving arc:
\begin{align}
\sum_{j\in I}x_{0jkr}&=u_{kr}, &\sum_{i\in I}x_{i0kr}&=u_{kr}, &&k\in K,r\in R_k, \label{eq:depot-degree}\\
\sum_{\substack{j\in N\\j\ne i}}x_{ijkr}&=y_{ikr}, &\sum_{\substack{j\in N\\j\ne i}}x_{jikr}&=y_{ikr}, &&i\in I,k\in K,r\in R_k. \label{eq:customer-degree}
\end{align}
Single-commodity flow \citep{gavish1978travelling} eliminates disconnected subtours:
\begin{align}
\sum_{\substack{j\in N\\j\ne i}}F_{jikr}-\sum_{\substack{j\in N\\j\ne i}}F_{ijkr}&=y_{ikr}, &&i\in I,k\in K,r\in R_k, \label{eq:flow-balance}\\
\sum_{j\in I}F_{0jkr}-\sum_{j\in I}F_{j0kr}&=\sum_{i\in I}y_{ikr}, &&k\in K,r\in R_k, \label{eq:flow-depot}\\
0\le F_{ijkr}&\le M_{ijk}x_{ijkr}, &&i,j\in N,i\ne j,k\in K,r\in R_k. \label{eq:flow-capacity}
\end{align}
Let $\bar C_\theta=\min\{\lfloor Q_\theta/\min_{i\in I}q_i\rfloor,\,C^{\max}\}$, where $C^{\max}$ is the optional trip-size cap of Section~\ref{sec:problem} ($C^{\max}=\infty$ if none is imposed). We use the tightened flow constants $M_{ijk}=\bar C_{\theta(k)}$ for arcs from the DC to a customer, $M_{ijk}=\max\{\bar C_{\theta(k)}-1,0\}$ for customer-to-customer arcs, and $M_{ijk}=0$ for arcs returning to the DC. Trip size and capacity are enforced by
\begin{align}
\sum_{i\in I}y_{ikr}&\le \bar C_{\theta(k)} u_{kr}, & Q_{kr}&\le Q_{\theta(k)} u_{kr}, &&k\in K,r\in R_k. \label{eq:trip-capacity}
\end{align}
Access bans are imposed by fixing $y_{ikr}=0$ for every $k\in K_\theta$, $r\in R_k$, and $i\in I^{a}$ with $(\theta,a)\in\mathcal{B}$.

\subsection{Tariff-cell selection}\label{sec:arc-tariff}

Exactly one tariff cell of the corresponding vehicle type is selected for each active trip:
\begin{equation}\label{eq:one-cell}
\sum_{z\in Z}\sum_{\ell\in B_{\theta(k)}}\lambda_{z\ell kr}=u_{kr},\qquad k\in K,r\in R_k.
\end{equation}
The selected load band must contain the trip load:
\begin{align}
Q_{kr}&\ge q_{\theta(k)\ell}^-\sum_{z\in Z}\lambda_{z\ell kr}, &&\ell\in B_{\theta(k)},k\in K,r\in R_k, \label{eq:band-lb}\\
Q_{kr}&\le q_{\theta(k)\ell}^+\sum_{z\in Z}\lambda_{z\ell kr}+Q_{\theta(k)}\left(1-\sum_{z\in Z}\lambda_{z\ell kr}\right), &&\ell\in B_{\theta(k)},k\in K,r\in R_k. \label{eq:band-ub}
\end{align}
The selected zone must equal the maximum tariff zone reached by the trip. For every customer $i$ and trip $(k,r)$,
\begin{equation}\label{eq:zone-cover}
y_{ikr}\le\sum_{\substack{z\in Z:z\ge f_i}}\sum_{\ell\in B_{\theta(k)}}\lambda_{z\ell kr},\qquad i\in I,k\in K,r\in R_k.
\end{equation}
If zone $z$ is selected, at least one customer in that zone must be served:
\begin{equation}\label{eq:zone-witness}
\sum_{i\in I:f_i=z}y_{ikr}\ge\sum_{\ell\in B_{\theta(k)}}\lambda_{z\ell kr},\qquad z\in Z,k\in K,r\in R_k.
\end{equation}
Constraints~\eqref{eq:zone-cover} prevent the selection of a zone lower than that of any served customer, while constraints~\eqref{eq:zone-witness} prevent the selection of a zone higher than the farthest zone reached. Together, they ensure that the trip is charged according to its actual farthest zone and to the tariff of the vehicle type that performs it.

\subsection{Farthest customer and route restrictions}\label{sec:arc-detour}

One served customer is designated as farthest in each active trip:
\begin{align}
\sum_{i\in I}p_{ikr}&=u_{kr}, &p_{ikr}&\le y_{ikr}, &&i\in I,k\in K,r\in R_k, \label{eq:farthest-select}\\
\rho_{kr}&=\sum_{i\in I}d_{0i}p_{ikr}, &\rho_{kr}&\ge d_{0i}y_{ikr}, &&i\in I,k\in K,r\in R_k. \label{eq:farthest-radius}
\end{align}
The detour and total route-length restrictions~\eqref{eq:absolute-detour}--\eqref{eq:route-length-limit} are linearized as
\begin{align}
L_{kr}-2\rho_{kr}&\le\Delta_A\bar d\,u_{kr}, &&k\in K,r\in R_k, \label{eq:arc-abs-detour}\\
L_{kr}-2\rho_{kr}&\le\Delta_R\rho_{kr}, &&k\in K,r\in R_k, \label{eq:arc-rel-detour}\\
L_{kr}&\le\Delta_K\bar d\,u_{kr}, &&k\in K,r\in R_k. \label{eq:arc-length}
\end{align}

\subsection{Working time and access charges}\label{sec:arc-cordon}

The sum of travel and service times assigned to a vehicle-day cannot exceed the working-time budget of its type:
\begin{equation}\label{eq:working-time}
\sum_{r\in R_k}\left(\frac{L_{kr}}{v_{\theta(k)}}+\sum_{i\in I}\sigma_i y_{ikr}\right)\le H_{\theta(k)}a_k,\qquad k\in K.
\end{equation}
The charge indicators are linked to service inside each charged area:
\begin{align}
c_{ka}&\ge y_{ikr}, &&k\in K,\ a\in\mathcal{A}^{+}_{\theta(k)},\ i\in I^{a},\ r\in R_k, \label{eq:cordon-lb}\\
c_{ka}&\le a_k, &&k\in K,\ a\in\mathcal{A}^{+}_{\theta(k)}. \label{eq:cordon-ub}
\end{align}
Since $\tau_{\theta(k)a}>0$ in the objective for every $a\in\mathcal{A}^{+}_{\theta(k)}$, these constraints make $c_{ka}$ equal to one precisely when an active vehicle-day serves at least one customer of area $a$. Variables $c_{ka}$ are not indexed by trip, which captures the fact that each charge is paid at most once per vehicle-day. For nested areas, a customer of the inner area belongs to both $I^{a}$ sets, so constraints~\eqref{eq:cordon-lb} activate both charges, and areas in which the type is exempt require no variables.

Finally, the variable domains are
\begin{align}
a_k&\in\{0,1\}, \quad c_{ka}\in\{0,1\}, &&k\in K,\ a\in\mathcal{A}^{+}_{\theta(k)}, \label{eq:dom-vehicle}\\
u_{kr}&\in\{0,1\},\ \rho_{kr}\ge0, &&k\in K,r\in R_k, \label{eq:dom-slot}\\
y_{ikr},p_{ikr}&\in\{0,1\}, &&i\in I,k\in K,r\in R_k, \label{eq:dom-assign}\\
x_{ijkr}&\in\{0,1\},\ F_{ijkr}\ge0, &&i,j\in N,i\ne j,k\in K,r\in R_k, \label{eq:dom-arc}\\
\lambda_{z\ell kr}&\in\{0,1\}, &&z\in Z,\ell\in B_{\theta(k)},k\in K,r\in R_k. \label{eq:dom-tariff}
\end{align}

\section{Route-pool and schedule-based formulations with column generation}\label{sec:cg}

The Arc-MILP contains a large number of symmetric vehicle-day and trip-slot indices, and its linear relaxation is weakened by the big-$M$ linking constraints required by the tariff and detour logic. A natural alternative is a Dantzig--Wolfe reformulation \citep{dantzig1960decomposition} in which each column represents a complete vehicle-day of a given type. This representation moves the tariff, detour, working-time, and access-charge logic into the definition of the columns, so that the master problem only needs to cover customers and respect the number of vehicle-days available of each type. Such set-partitioning reformulations are standard in multi-trip routing \citep{azi2010exact,mingozzi2013exact,paradiso2020exact}.

\subsection{Complete feasible-route pool}\label{sec:cg-pool}

Because the detour and length limits~\eqref{eq:absolute-detour}--\eqref{eq:route-length-limit} do not depend on the vehicle type, the complete feasible-route pool $\Omega$ is built once with the largest capacity of the fleet, $Q_{\max}=\max_{\theta\in\Theta}Q_\theta$, and each route receives type-dependent attributes afterward. A route contains at most $\bar C_{\max}=\max_{\theta\in\Theta}\bar C_\theta=\min\{\lfloor Q_{\max}/\min_{i\in I}q_i\rfloor,\,C^{\max}\}$ customers. For each candidate customer set, the shortest closed tour is computed exactly with the Held--Karp dynamic programming algorithm \citep{held1962dynamic}, and the set is retained if its shortest-tour length satisfies the detour and total-length restrictions. Since these restrictions are upper bounds on functions that are nondecreasing in $L(S)$, evaluating the shortest closed tour is sufficient to decide whether any feasible sequence exists for $S$.

The enumeration exploits a downward-closure property. If $S$ is a feasible customer set with farthest customer $f$, every subset of $S$ that contains $f$ has the same radius $r(S)$ and a shortest tour that is not longer, and is therefore feasible. Hence, feasible sets are generated level by level and extended only with customers closer to the DC than their current farthest customer, and a candidate set is evaluated only if all its subsets obtained by removing a customer other than its farthest one are feasible. This yields a feasible-route pool $\Omega$ that is complete for trips with at most $\bar C_{\max}$ customers; under a finite cap $C^{\max}$, it is complete for the capped problem.

For route $\omega$ serving set $I_\omega$, define its tariff zone and area exposures
\begin{equation}
z_\omega=\max_{i\in I_\omega}f_i,\qquad
e_{\omega a}=\mathbf{1}[I_\omega\cap I^{a}\ne\emptyset],\quad a\in\mathcal{A}.
\end{equation}
Route $\omega$ is feasible for type $\theta$ if $\sum_{i\in I_\omega}q_i\le Q_\theta$, $|I_\omega|\le\bar C_\theta$, and $e_{\omega a}=0$ for every $(\theta,a)\in\mathcal{B}$; we write $\Omega_\theta$ for these routes. For $\omega\in\Omega_\theta$, its duration and tariff are
\begin{equation}
t^\theta_\omega=\frac{L(I_\omega)}{v_\theta}+\sum_{i\in I_\omega}\sigma_i,\qquad
h^\theta_\omega=c^\theta_{z_\omega,\ell_\theta(\omega)},
\end{equation}
where $\ell_\theta(\omega)$ is the load band of type $\theta$ that contains $\sum_{i\in I_\omega}q_i$.

\subsection{Route-pool formulation}\label{sec:cg-routepool}

Because $t^\theta_\omega$ is computed from the shortest closed tour of $I_\omega$, any trip that serves the same customer set through a different sequence is dominated for every type: it has the same tariff and exposures, and it requires at least the same working time. Consequently, an optimal solution of the problem can be obtained by selecting routes from $\Omega$ and assigning them to vehicle-days. Let $x_{\omega k}$ indicate that route $\omega$ is performed by vehicle-day $k$, and let $g_{ka}$ indicate that vehicle-day $k$ pays the charge of area $a$. The route-pool formulation is
\begin{align}
\min\quad & \sum_{k\in K}\sum_{\omega\in\Omega_{\theta(k)}}h^{\theta(k)}_\omega x_{\omega k}+\sum_{k\in K}\sum_{a\in\mathcal{A}^{+}_{\theta(k)}}\tau_{\theta(k)a}\,g_{ka}, \label{eq:rpobj}\\
\text{s.t.}\quad & \sum_{k\in K}\sum_{\omega\in\Omega_{\theta(k)}:i\in I_\omega}x_{\omega k}=1, && i\in I, \label{eq:rpcover}\\
& \sum_{\omega\in\Omega_{\theta(k)}}t^{\theta(k)}_\omega x_{\omega k}\le H_{\theta(k)}, && k\in K, \label{eq:rptime}\\
& \sum_{\omega\in\Omega_{\theta(k)}:i\in I_\omega}x_{\omega k}\le g_{ka}, && k\in K,\ a\in\mathcal{A}^{+}_{\theta(k)},\ i\in I^{a}, \label{eq:rpcordon}\\
& \sum_{\omega\in\Omega_{\theta(k)}}|I_\omega|\,x_{\omega k}\ge\sum_{\omega\in\Omega_{\theta(k)}}|I_\omega|\,x_{\omega,k+1}, && k,k+1\in K_\theta,\ \theta\in\Theta, \label{eq:rpsym}\\
& x_{\omega k},\,g_{ka}\in\{0,1\}, && k\in K,\ \omega\in\Omega_{\theta(k)},\ a\in\mathcal{A}^{+}_{\theta(k)}. \label{eq:rpdomain}
\end{align}
Constraints~\eqref{eq:rpcover} serve every customer exactly once, constraints~\eqref{eq:rptime} impose the working-time limit of each type, and constraints~\eqref{eq:rpcordon} activate the charge of area $a$ whenever vehicle-day $k$ performs a route that serves a customer of $I^{a}$. Since every customer is served at most once, constraints~\eqref{eq:rpcordon} are equivalent to the disaggregated linking $x_{\omega k}\le g_{ka}$ for every route exposed to $a$, imply it in the linear relaxation, and require only $|I^{a}|$ rows per vehicle-day and area instead of one row per exposed route. Constraints~\eqref{eq:rpsym} break symmetry among consecutive vehicle-days of the same type. Since the coverage constraints are equalities, routes assigned to the same vehicle-day are necessarily customer-disjoint. Unlike the Arc-MILP, this formulation contains no routing variables, because route feasibility and duration are certified during pool construction. When $\Omega$ is complete, the optimal value of~\eqref{eq:rpobj}--\eqref{eq:rpdomain} equals the optimal value of the problem.

In the solution method, formulation~\eqref{eq:rpobj}--\eqref{eq:rpdomain} is used over subsets of $\Omega$: over the routes with few customers, stopped at its first feasible solution, to obtain an initial solution, and over the routes of the generated columns to recover the final integer solution (Section~\ref{sec:cg-recombination}). For each $k$, the binary solutions of constraints~\eqref{eq:rptime} and~\eqref{eq:rpcordon} that select at least one route are precisely the vehicle-day schedules of type $\theta(k)$ defined below, and these subsystems are identical for all vehicle-days of the same type. The schedule master of Section~\ref{sec:cg-master} is therefore the Dantzig--Wolfe reformulation of the route-pool formulation obtained by convexifying these subsystems and aggregating the vehicle-days of each type. Its linear relaxation is at least as strong as that of~\eqref{eq:rpobj}--\eqref{eq:rpdomain} without the symmetry-breaking constraints~\eqref{eq:rpsym}.

\subsection{Vehicle-day schedules and master problem}\label{sec:cg-master}

A feasible vehicle-day schedule $\pi$ of type $\theta$ is a nonempty collection of pairwise customer-disjoint routes of $\Omega_\theta$ whose total duration does not exceed $H_\theta$:
\begin{align}
I_\omega\cap I_{\omega'}&=\emptyset, &&\omega\ne\omega',\ \omega,\omega'\in\pi,\\
\sum_{\omega\in\pi}t^\theta_\omega&\le H_\theta.
\end{align}
Let $e_{\pi a}=\max_{\omega\in\pi}e_{\omega a}$ be the exposure of the schedule to area $a$, and
\begin{equation}\label{eq:schedule-cost}
h_\pi=\sum_{\omega\in\pi}h^\theta_\omega+\sum_{a\in\mathcal{A}}\tau_{\theta a}\,e_{\pi a}
\end{equation}
its cost. Define $a_{i\pi}=1$ if schedule $\pi$ serves customer $i$, let $\Pi_\theta$ be the set of schedules of type $\theta$, and let $\mu_\pi$ indicate the selection of schedule $\pi$. The typed set-partitioning master is
\begin{align}
\min\quad &\sum_{\theta\in\Theta}\sum_{\pi\in\Pi_\theta}h_\pi\mu_\pi, \label{eq:spobj}\\
\text{s.t.}\quad &\sum_{\theta\in\Theta}\sum_{\pi\in\Pi_\theta}a_{i\pi}\mu_\pi=1, &&i\in I, \label{eq:spcover}\\
&\sum_{\pi\in\Pi_\theta}\mu_\pi\le m_\theta, &&\theta\in\Theta, \label{eq:spfleet}\\
&\mu_\pi\in\{0,1\}, &&\pi\in\Pi_\theta,\ \theta\in\Theta. \label{eq:spbinary}
\end{align}
Column generation \citep{desaulniers2005column,lubbecke2005selected} solves the linear relaxation of~\eqref{eq:spobj}--\eqref{eq:spbinary}. The restricted master problem (RMP) is defined over subsets $\Pi'_\theta\subseteq\Pi_\theta$ and is initialized with the schedules of a feasible integer solution (Section~\ref{sec:cg-algorithm}), so it is feasible at every iteration and no artificial variables are required. Columns are identified by their type and the set of customers they serve; if a newly generated schedule covers the same customers as an existing column of the same type, only the cheaper of the two is kept. Let $\alpha_i$ be the dual value of customer-cover row $i$ and $\gamma_\theta\le0$ the dual value of the fleet constraint of type $\theta$. The reduced cost of schedule $\pi\in\Pi_\theta$ is
\begin{equation}\label{eq:redcost}
\bar h_\pi=h_\pi-\sum_{i\in I}a_{i\pi}\alpha_i-\gamma_\theta.
\end{equation}
A negative reduced-cost schedule can improve the RMP objective.

\subsection{Pricing problem}\label{sec:cg-pricing}

Pricing decomposes by vehicle type. The access charges are paid once per schedule and area, so their contribution is not additive over the routes of a schedule. To preserve linearity without enumerating the $2^{|\mathcal{A}^{+}_\theta|}$ exposure patterns, the exposure of the schedule to every charged area is represented by a binary variable $\varepsilon_a$. For route $\omega\in\Omega_\theta$, let $\bar h^\theta_\omega=h^\theta_\omega-\sum_{i\in I_\omega}\alpha_i$. The pricing problem of type $\theta$ is
\begin{align}
\bar h^{*}_\theta=\min\quad &\sum_{\omega\in\Omega_\theta}\bar h^\theta_\omega x_\omega+\sum_{a\in\mathcal{A}^{+}_\theta}\tau_{\theta a}\varepsilon_a-\gamma_\theta, \label{eq:pricingobj}\\
\text{s.t.}\quad &\sum_{\omega\in\Omega_\theta:i\in I_\omega}x_\omega\le1, && i\in I\setminus\textstyle\bigcup_{a\in\mathcal{A}^{+}_\theta}I^{a}, \label{eq:pricingdisjoint}\\
&\sum_{\omega\in\Omega_\theta}t^\theta_\omega x_\omega\le H_\theta, \label{eq:pricingtime}\\
&\sum_{\omega\in\Omega_\theta:i\in I_\omega}x_\omega\le\varepsilon_a, && a\in\mathcal{A}^{+}_\theta,\ i\in I^{a}, \label{eq:pricingexposure}\\
&x_\omega,\ \varepsilon_a\in\{0,1\}, && \omega\in\Omega_\theta,\ a\in\mathcal{A}^{+}_\theta. \label{eq:pricingbinary}
\end{align}
Constraints~\eqref{eq:pricingexposure} merge customer disjointness and exposure for the customers of charged areas, in the same way as~\eqref{eq:rpcordon}, so every solution is a valid schedule; the all-zero solution corresponds to the empty schedule, of value $-\gamma_\theta$, so that $\bar h^{*}_\theta\le-\gamma_\theta$. Since every $\tau_{\theta a}$ is positive for $a\in\mathcal{A}^{+}_\theta$, $\varepsilon_a$ equals the exposure of the selected schedule at any optimal solution, and the areas in which the type is exempt need no variables. Removing a route with $\bar h^\theta_\omega\ge0$ from an improving schedule keeps it feasible and does not increase its reduced cost, because the access charges can only decrease. Therefore,~\eqref{eq:pricingobj}--\eqref{eq:pricingbinary} is restricted to the routes with $\bar h^\theta_\omega<0$ without losing exactness, which considerably reduces the size of the pricing problem in the later iterations. The pricing models are built once per type, and only the objective coefficients and the bounds of the routes are updated between iterations.

Before the exact pricing problems are solved, a greedy heuristic is applied to each type. The routes of $\Omega_\theta$ with negative reduced cost are sorted by several criteria (reduced cost, reduced cost per hour of duration, and three randomly perturbed orders). From each of the first routes of every order, a schedule is built by scanning the order and adding every customer-disjoint route that fits in the remaining working time and whose reduced cost plus the charges of the areas it newly exposes is negative. The schedules with reduced cost below $-\epsrc$ are added to the RMP.

For any $\alpha$ and any $\gamma\le0$, every feasible solution $\mu$ of the linear relaxation of~\eqref{eq:spobj}--\eqref{eq:spbinary} satisfies
\begin{equation}\label{eq:lagrangian}
\sum_{\theta\in\Theta}\sum_{\pi\in\Pi_\theta}h_\pi\mu_\pi
=\sum_{i\in I}\alpha_i+\sum_{\theta\in\Theta}\gamma_\theta\sum_{\pi\in\Pi_\theta}\mu_\pi+\sum_{\theta\in\Theta}\sum_{\pi\in\Pi_\theta}\bar h_\pi\mu_\pi
\ \ge\ \sum_{i\in I}\alpha_i+\sum_{\theta\in\Theta}m_\theta\big(\gamma_\theta+\bar h^{*}_\theta\big).
\end{equation}
Here $\bar h^{*}_\theta$ denotes the minimum reduced cost over all schedules of type $\theta$, including the empty one, whose reduced cost is $-\gamma_\theta\ge0$. Hence $\bar h_\pi\ge\bar h^{*}_\theta$ for every $\pi\in\Pi_\theta$ and $\gamma_\theta+\bar h^{*}_\theta\le0$, so the inequality follows from $\sum_{\pi\in\Pi_\theta}\mu_\pi\le m_\theta$. The right-hand side is therefore a valid Lagrangian lower bound at every iteration in which all pricing problems are solved exactly, and it equals the linear-programming value of the master at convergence. Any valid lower bound on $\bar h^{*}_\theta$, such as the dual bound of a time-limited pricing solve, preserves its validity.

\subsection{Column-generation procedure}\label{sec:cg-algorithm}

The RMP is initialized with a feasible integer seed, that is, an assignment of routes to at most $m_\theta$ vehicle-days of each type that partitions the customer set. The seed is obtained by solving the route-pool formulation~\eqref{eq:rpobj}--\eqref{eq:rpdomain} over the routes with at most three customers and stopping at its first feasible solution. If no feasible solution is found, this limit is increased by one customer until the complete pool is considered. The seed is not optimized. Each pricing round first applies the greedy heuristic to every type. Only when the heuristic finds no improving schedule are the exact pricing problems solved, using a solution pool that may return several schedules in one call. Reduced costs are recomputed explicitly from each returned schedule through~\eqref{eq:schedule-cost} and~\eqref{eq:redcost}, rather than inferred from the pooled solver objective. If a time-limited exact solve returns no improving schedule but its dual bound is still below $-\epsrc$, a certification solve is performed with a longer time limit, a bound-oriented solver focus, and no solution-pool search. This distinction prevents a time-limited pricing solve from being mistaken for a convergence proof. All schedules returned by pricing are recorded, whether or not they improve the RMP, because their routes are used in the recombination step. Algorithm~\ref{alg:cg} summarizes the procedure.

\begin{algorithm}[htbp]
\footnotesize
\caption{Typed schedule-based column generation and recombination.}\label{alg:cg}
\begin{algorithmic}[1]
\Require Customer data, vehicle types and fleet sizes $m_\theta$, tariffs, areas and charges, and reduced-cost tolerance $\epsrc$
\Ensure Lower bound $\underline{z}$ and an integer solution of value $\bar z$
\State Build the route pool $\Omega$, complete for trips with at most $\bar C_{\max}$ customers, with $Q_{\max}$ and the exact closed-tour oracle; compute $\Omega_\theta$, $t^\theta_\omega$, $h^\theta_\omega$, and $e_{\omega a}$ for every type
\State Obtain a feasible seed by solving~\eqref{eq:rpobj}--\eqref{eq:rpdomain} over the routes of $\Omega$ with at most three customers until its first feasible solution, increasing this limit if none is found; initialize the RMP with its schedules
\State Set $\mathcal{G}\gets\emptyset$ (routes of all generated schedules), $\underline{z}_{\mathrm{Lag}}\gets-\infty$, and certified $\gets$ false
\While{the time limit is not reached}
\State Solve the RMP and obtain dual values $(\alpha,\gamma)$
\State Apply the greedy heuristic to every type $\theta$; add schedules with $\bar h_\pi<-\epsrc$ and their routes to $\mathcal{G}$
\If{no schedule was added}
\For{each type $\theta\in\Theta$}
\State Solve~\eqref{eq:pricingobj}--\eqref{eq:pricingbinary} over $\{\omega\in\Omega_\theta:\bar h^\theta_\omega<0\}$ with a solution pool; obtain schedules and a bound $b_\theta\le\bar h^{*}_\theta$
\If{no returned schedule has $\bar h_\pi<-\epsrc$ and $b_\theta<-\epsrc$}
\State Re-solve in certification mode and update $b_\theta$
\EndIf
\State Add the returned schedules with $\bar h_\pi<-\epsrc$ to the RMP and the routes of all returned schedules to $\mathcal{G}$
\EndFor
\State $\underline{z}_{\mathrm{Lag}}\gets\max\big\{\underline{z}_{\mathrm{Lag}},\ \sum_{i}\alpha_i+\sum_{\theta}m_\theta(\gamma_\theta+b_\theta)\big\}$
\If{no schedule was added}
\State certified $\gets$ ($b_\theta\ge-\epsrc$ for every $\theta$); \textbf{break}
\EndIf
\EndIf
\EndWhile
\State $\underline{z}\gets$ the final RMP value if certified; otherwise the larger of $\underline{z}_{\mathrm{Lag}}$ and the LP value of~\eqref{eq:rpobj}--\eqref{eq:rpdomain} over $\Omega$
\State Solve~\eqref{eq:rpobj}--\eqref{eq:rpdomain} restricted to the routes of the RMP columns and $\mathcal{G}$, starting from the seed and stopping when its value reaches $\lceil\underline{z}\rceil$
\State $\bar z\gets$ the better of the seed and the recombined solution
\end{algorithmic}
\end{algorithm}

\subsection{Recombination over the generated routes}\label{sec:cg-recombination}

Column generation solves the linear relaxation of the schedule master, so the final RMP solution may be fractional. A restricted integer master that imposes $\mu_\pi\in\{0,1\}$ over the generated columns only recombines complete schedules. Instead, the integer solution is recovered by solving the route-pool formulation~\eqref{eq:rpobj}--\eqref{eq:rpdomain} restricted to the routes that appear in the RMP columns or in any schedule returned by pricing. In this recombination model, every route may be assigned to any vehicle-day whose type admits it, and the access charges and working-time limits are recomputed for the new assignment. Any integer solution of the restricted integer master is feasible for the recombination model (each selected schedule assigns its routes to one vehicle-day of its type), so the recombination value is never worse. The model is solved with aggressive clique cuts, since the coverage rows define set-packing structures over the route variables, with the seed as a starting solution and with an objective stop at $\lceil\underline{z}\rceil$. The method returns the better of the seed and the recombined solution.

\subsection{Exactness and scope}\label{sec:scope}

For trips with at most $\bar C_\theta$ customers, route-pool completeness follows from the downward-closure enumeration and the exact evaluation of every candidate set through its shortest closed tour. Pricing is therefore exact over the complete typed route pool. If every type certifies nonnegative reduced cost, the final RMP objective is the linear-programming optimum of the complete typed schedule master, which is a lower bound on the optimal value of the problem. Otherwise, the Lagrangian bound~\eqref{eq:lagrangian} and the linear relaxation of the route-pool formulation remain valid lower bounds. When all tariffs and charges are integer, every integer solution has an integer cost, so the lower bound can be rounded up to $\lceil\underline{z}\rceil$. When a finite cap $C^{\max}$ is imposed, the pool, the bounds, and any optimality statement refer to the capped problem. Since its feasible set is contained in that of the uncapped problem, its optimal value is an upper bound on the uncapped optimum, and its lower bounds are not valid for the uncapped problem.

The recombined solution is not, by itself, a branch-and-price solution \citep{barnhart1998branch}, because the routes of an optimal integer solution need not appear among the generated routes. Its value $\bar z$ is therefore an upper bound, and optimality is claimed only when $\bar z=\lceil\underline{z}\rceil$. Otherwise, since the final duals are optimal for the complete master, the cost of any integer solution is at least $\underline{z}$ plus the reduced costs of its columns, and the gap can be closed by enumerating every schedule whose reduced cost does not exceed $\bar z-\underline{z}$ and solving the integer master over these columns \citep{baldacci2008exact,paradiso2020exact}. The main scalability limitation of the route-pool approach is exponential subset enumeration when the largest vehicle capacity permits larger trips. Larger applications would require integrated route generation, for example a resource-constrained shortest-path pricing method \citep{feillet2004exact} that tracks load, travel length, farthest tariff zone, and area exposures for each vehicle type.

\section{Computational results}\label{sec:results}

This section reports the computational experiments. First, we describe the benchmark instances. Then, we compare the column-generation method with the Arc-MILP on instances of increasing size. Next, we analyze the sensitivity of the solutions to the access charges, the fleet composition, and the number of customers per trip. We also derive managerial insights for a city that sets the access charges. Finally, we apply the method to an instance built from geographic data of London. All experiments were conducted on a computer equipped with an Intel Core i7-11370H processor at 3.30 GHz and 32 GB of RAM. Both methods were implemented in Python 3.11 and solved with Gurobi 14.0 using eight threads. The time limit is 3600 seconds per run and includes all the phases of each method. In the column-generation method, 600 seconds of this limit are reserved for the recombination step, which can also use the time not consumed by the previous phases. Optimality gaps are computed as $100(\bar z-\lceil\underline{z}\rceil)/\bar z$, where $\bar z$ is the value of the best solution found and $\underline{z}$ is the lower bound of the method.

\subsection{Benchmark instances}\label{sec:instances}

To the best of our knowledge, no benchmark instances are available for the problem studied here, so we generated random instances with $|I|\in\{15,30,45,60\}$ customers. Ten instances were generated for each size, and those with 30 customers are also used in the sensitivity analysis and in the managerial insights. The DC is located at $(8,10)$, and distances are Euclidean. To ensure that the access charges are relevant, $\lceil 0.08|I|\rceil$ customers are located uniformly at random inside the congestion cordon, and the remaining customers are located uniformly at random in $[10,95]^2$. The cordon (CC) and the low-emission zone (LEZ) are circles centered at $(62,60)$ with radii 10 and 24, respectively, so the cordon is nested in the LEZ. The four tariff zones are delimited by distances of 35, 65, and 85 from the DC. Demands are integers drawn uniformly from $\{8,\ldots,12\}$, and service times are drawn uniformly from $[0.08,0.15]$ hours.

The fleet contains one vehicle-day of each type for every 15 customers. All types have a speed of 50 distance units per hour and a working-time limit of 8.5 hours, and Table~\ref{tab:vehicle_types} reports the remaining characteristics. The tariff is $c^\theta_{z\ell}=\phi_\theta(\beta_z+\eta_\ell)$, rounded to the nearest integer, where $\phi_\theta$ is a type factor, $\beta=(70,92,120,151)$ contains the base prices of the zones, and $\eta=(0,16,27,36)$ contains the increments of the load bands. The route limits are $\Delta_A=0.20$, $\Delta_R=0.30$, and $\Delta_K=2.15$, and at most $C^{\max}=5$ customers are allowed per trip.

\begin{table}[htbp]
\centering
\caption{Characteristics of the vehicle types.}\label{tab:vehicle_types}
\footnotesize
\begin{tabular}{lccccc}
\toprule
Type $\theta$ & $Q_\theta$ & $\phi_\theta$ & Upper limits of the load bands & $\tau_{\theta,\mathrm{LEZ}}$ & $\tau_{\theta,\mathrm{CC}}$\\
\midrule
$S$ (small electric van) & 25 & 0.80 & 8, 16, 22, 25 & 0 & 0\\
$M$ (medium truck) & 35 & 1.00 & 12, 23, 30, 35 & 20 & 40\\
$L$ (large truck) & 50 & 1.25 & 17, 33, 43, 50 & 45 & 80\\
\bottomrule
\end{tabular}
\end{table}

\subsection{Computational performance}\label{sec:performance}

Table~\ref{tab:performance} compares the column-generation method with the Arc-MILP. With 15 customers, the Arc-MILP solves the ten instances to optimality in 363.6 seconds on average, with times between 123 and 1286 seconds. The column-generation method finds a solution of optimal value in all of them and requires 2.5 seconds on average (3.8 seconds at most). The linear relaxation of the schedule master is certified in every instance, and the average gap is 2.0\% (5.3\% at most). Since the solutions found are optimal according to the Arc-MILP, this gap is due only to the difference between the linear relaxation of the master and the integer optimum, and not to the quality of the solutions.

With 30 customers, the Arc-MILP does not prove optimality in any instance within the time limit, and its average gap is 25.6\% (between 19.2\% and 35.4\%). The column-generation method certifies the linear relaxation in the ten instances, obtains an average gap of 1.8\% (3.1\% at most), and requires 25.2 seconds on average (44.8 seconds at most). It also finds a better solution in every instance, since the solutions of the Arc-MILP are 5.1\% more expensive on average, with differences between 0.2\% and 11.3\%. The advantage is larger in the lower bounds, which are between 18.7\% and 39.0\% higher than those of the Arc-MILP. The solutions of the column-generation method also consolidate more demand per trip: they use 8.2 trips on average, compared with 9.4 for the Arc-MILP, and their average load factor is 94.7\% instead of 88.2\%.

The difference between the two methods widens with 45 customers. The Arc-MILP reaches the time limit in the ten instances with an average gap of 43.8\% (between 32.7\% and 47.4\%), and its solutions are 23.1\% more expensive than those of the column-generation method, with differences between 13.4\% and 35.1\%. The column-generation method obtains an average gap of 1.7\% (2.5\% at most), similar to the gaps observed in the smaller instances, and requires 408.1 seconds on average (956.3 seconds at most). The linear relaxation is certified in eight of the ten instances, whereas the lower bound of the other two is the Lagrangian bound. The lower bounds are between 30.0\% and 50.2\% higher than those of the Arc-MILP. The average number of trips is 11.7 for the column-generation method and 15.3 for the Arc-MILP, with load factors of 96.3\% and 80.6\%, respectively.

\begin{table}[htbp]
\centering
\caption{Computational performance by instance size (averages over ten instances).}\label{tab:performance}
\footnotesize
\setlength{\tabcolsep}{4.5pt}
\begin{tabular}{rrrrrrrrrrrrr}
\toprule
 & \multicolumn{6}{c}{Column generation} & \multicolumn{6}{c}{Arc-MILP}\\
\cmidrule(lr){2-7}\cmidrule(l){8-13}
 & Gap & Dev. & Time & & & Load & Gap & Dev. & Time & & & Load\\
$|I|$ & (\%) & (\%) & (s) & Vehicles & Trips & (\%) & (\%) & (\%) & (s) & Vehicles & Trips & (\%)\\
\midrule
15 & 2.0 & 0.0 & 2.5 & 3.0 & 5.0 & 85.3 & 0.0 & 0.0 & 363.6 & 3.0 & 5.0 & 85.3\\
30 & 1.8 & 0.0 & 25.2 & 4.9 & 8.2 & 94.7 & 25.6 & 5.1 & 3605.6 & 5.7 & 9.4 & 88.2\\
45 & 1.7 & 0.0 & 408.1 & 7.1 & 11.7 & 96.3 & 43.8 & 23.1 & 3600.3 & 8.3 & 15.3 & 80.6\\
60 & 3.9 & -- & 2619.2 & 8.7 & 15.4 & 96.6 & n/a$^{*}$ & n/a$^{*}$ & n/a$^{*}$ & n/a$^{*}$ & n/a$^{*}$ & n/a$^{*}$\\
\bottomrule
\end{tabular}

\smallskip
\begin{minipage}{0.95\textwidth}\scriptsize
Gap: difference between the best solution and the lower bound of each method. Dev.: deviation from the best solution found by either method (not reported with 60 customers, since only one method is available). Vehicles: number of vehicle-days used. Load: total load over total capacity of the trips performed. $^{*}$n/a: the Arc-MILP could not solve any of the instances of this size.
\end{minipage}
\end{table}

With 60 customers, only the results of the column-generation method are reported, because the Arc-MILP could not solve any of the instances of this size. The column-generation method finds feasible solutions in the ten instances, with an average gap of 3.9\% and an average time of 2619.2 seconds, and three runs reach the time limit. The average gap is determined by the three instances with the largest route pools (between approximately 761,000 and 1,089,000 routes), whose gaps are 5.1\%, 10.3\%, and 11.1\%. In the other seven instances, the average gap is 1.7\% (2.6\% at most), similar to the gaps obtained with fewer customers. The linear relaxation is certified in two instances, whereas the Lagrangian bound is used in the other eight. In the three instances with the largest gaps, the column generation stops before this bound converges, so part of the gap may be due to the lower bound and not to the quality of the solutions. The solutions use 15.4 trips on average, with a load factor of 96.6\%.

\subsection{Sensitivity analysis}\label{sec:sensitivity}

\begin{figure}[htbp]
\centering
\includegraphics[width=0.85\textwidth]{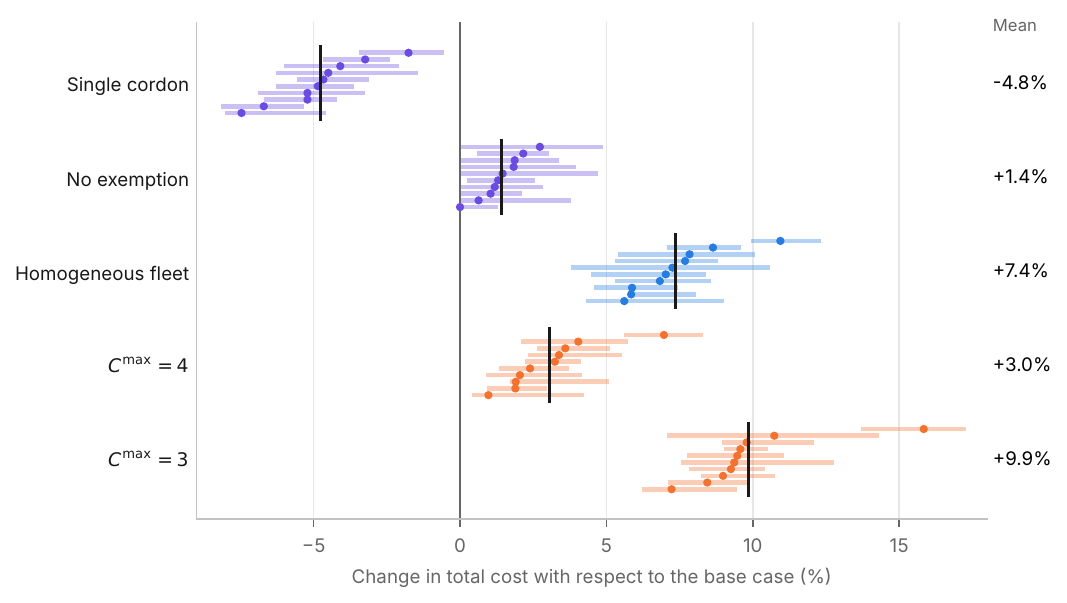}
\caption{Change in total cost with respect to the base case for each instance. Dots compare the best solutions found, horizontal bars show the range of the change between the optimal values that is guaranteed by the bounds, and vertical lines indicate the mean.}
\label{fig:cost_change}
\end{figure}

The sensitivity analysis uses ten random instances with 30 customers, a mixed fleet with two vehicle-days of each type, nested areas, and $C^{\max}=5$ as the base case. One factor is modified at a time while the customer locations, demands, and service times of each instance remain unchanged, so all comparisons are paired. The variants remove the low-emission zone (single cordon), charge type $S$ 10 in the low-emission zone and 20 in the congestion cordon (no exemption), replace the fleet with six vehicle-days of type $M$ (homogeneous), or reduce $C^{\max}$ to four and three. The linear relaxation of the schedule master was certified in the 60 runs, with an average total time of 20 seconds and a maximum of 72 seconds. Table~\ref{tab:sensitivity} compares best solutions found, and the lower bounds are used to verify whether the direction of each effect holds for the optimal values. Figure~\ref{fig:cost_change} shows the change in every instance together with the range guaranteed by the bounds.

\begin{table}[htbp]
\centering
\caption{Sensitivity analysis with 30 customers (averages over ten instances).}\label{tab:sensitivity}
\scriptsize
\setlength{\tabcolsep}{2.9pt}
\begin{tabular}{lrrcrrrrrrr}
\toprule
 & & Change & Range & Charges & & Load & & \multicolumn{3}{c}{Customers served}\\
\cmidrule(l){9-11}
Variant & Cost & (\%) & (\%) & (\%) & Trips & (\%) & Distance & $S$ & $M$ & $L$\\
\midrule
Base & 1420.3 & -- & -- & 4.3 & 8.2 & 94.7 & 1420 & 6.2 & 5.1 & 18.7\\
Single cordon & 1352.1 & $-4.8$ & $[-7.5,\,-1.8]$ & 1.2 & 7.8 & 94.9 & 1363 & 3.5 & 7.4 & 19.1\\
No exemption & 1440.6 & $+1.4$ & $[0.0,\,2.7]$ & 6.5 & 7.9 & 95.3 & 1360 & 3.8 & 7.9 & 18.3\\
Homogeneous & 1524.3 & $+7.4$ & $[5.6,\,10.9]$ & 5.9 & 9.2 & 93.8 & 1565 & 0.0 & 30.0 & 0.0\\
$C^{\max}=4$ & 1462.9 & $+3.0$ & $[1.0,\,7.0]$ & 3.0 & 9.0 & 88.5 & 1521 & 5.8 & 10.6 & 13.6\\
$C^{\max}=3$ & 1559.7 & $+9.9$ & $[7.2,\,15.8]$ & 1.6 & 10.9 & 81.7 & 1750 & 10.9 & 12.5 & 6.6\\
\bottomrule
\end{tabular}

\smallskip
\begin{minipage}{0.97\textwidth}\scriptsize
Change and range: average, minimum, and maximum variation of the best solution value with respect to the base case of the same instance. Charges: share of the access charges in the total cost. Load: total load over total capacity of the trips performed. Customers served: average number of customers served by each vehicle type.
\end{minipage}
\end{table}

Removing the low-emission zone reduces the cost by 4.8\% on average, and the reduction is confirmed by the bounds in the ten instances. Approximately two thirds of the saving corresponds to lower access charges, and the rest comes from lower trip tariffs, which indicates that the zone also restricts how customers are consolidated into trips.

In the base case, the exempt vehicles of type $S$ serve every customer of the congestion cordon in nine of the ten instances. When the exemption is removed, a single vehicle-day serves the cordon in every instance (it is of type $S$ in only three of them), and the average number of customers served by type $S$ falls from 6.2 to 3.8. The cost increases by only 1.4\% on average, because the solutions concentrate the cordon customers in one vehicle-day. The optimal cost cannot decrease when charges are added, but the bounds prove a strict increase in only two instances, so this effect should be regarded as small (at most 4.9\% in any instance according to the bounds).

\begin{figure}[htbp]
\centering
\includegraphics[width=\textwidth]{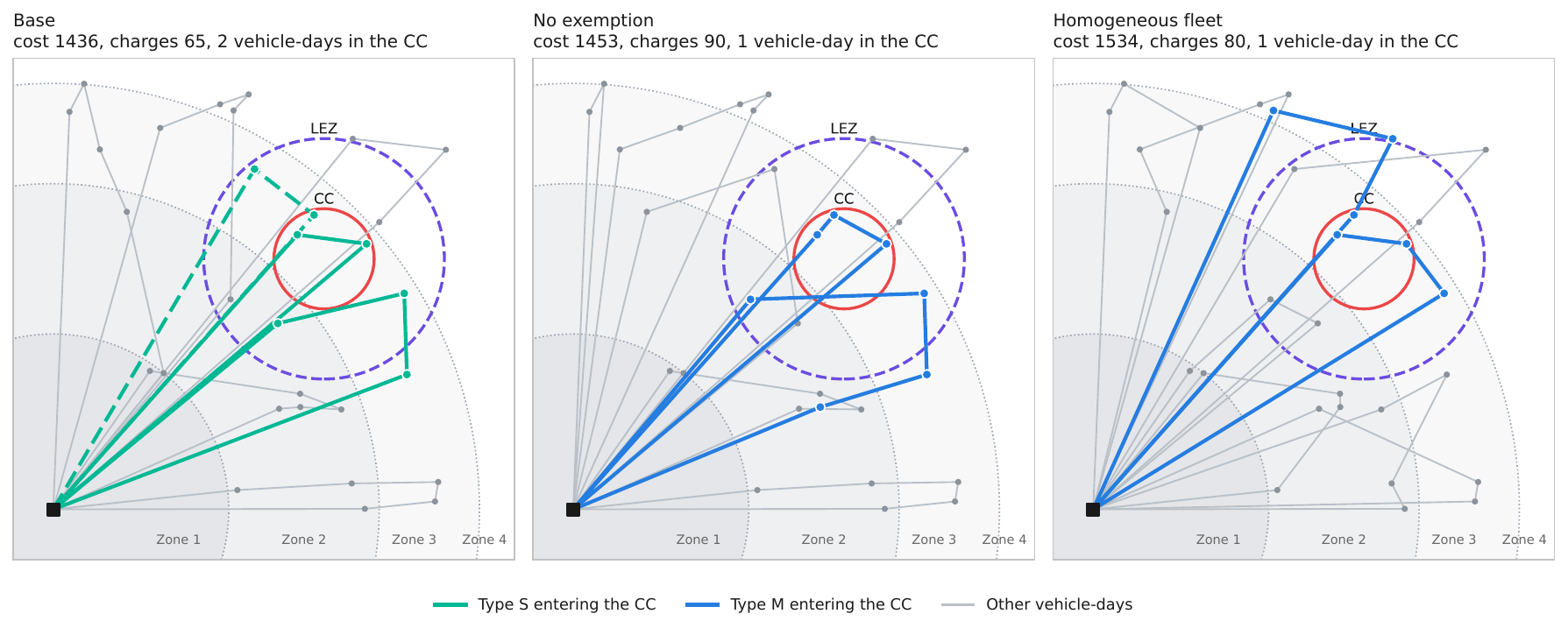}
\caption{Best solutions found for one illustrative instance with 30 customers. All the trips of the vehicle-days that serve the congestion cordon (CC) are highlighted, with a different line style for each vehicle-day.}
\label{fig:route_comparison}
\end{figure}

Figure~\ref{fig:route_comparison} illustrates these differences for one instance. In the base case, two vehicle-days of type $S$ serve the three customers of the cordon. Without the exemption, one vehicle-day of type $M$ serves them in a single trip. With the homogeneous fleet, one vehicle-day serves the cordon in both of its trips and pays the charge only once.

Replacing the mixed fleet with the same number of medium vehicles, whose total capacity is only 4.5\% lower, increases the cost by 7.4\% on average, and the bounds guarantee an increase of at least 3.8\% in every instance. The homogeneous fleet pays the cordon charge in every instance and loses the consolidation of the large vehicles, which serve 62\% of the customers in the base case.

The limit on the number of customers per trip has a nonlinear effect. Reducing it from five to four increases the cost by 3.0\%, whereas a limit of three increases it by 9.9\%, with 2.7 additional trips, a load factor that falls from 94.7\% to 81.7\%, and 23\% more distance. Both increases are confirmed by the bounds in the ten instances.

\subsection{Managerial insights}\label{sec:managerial}

This section examines the problem from the perspective of the city that sets the access charges. We consider the ten instances with 30 customers and vary three elements. First, all the access charges in Table~\ref{tab:vehicle_types} are multiplied by $\kappa\in\{0,1,2,3\}$, where $\kappa=0$ represents a city without charges and $\kappa=1$ corresponds to the base case. Second, the electric van $S$ is either exempt or not. Without the exemption, it pays 10 in the LEZ and 20 in the cordon, and these amounts are also multiplied by $\kappa$. Third, we consider two levels of demand in the cordon. In the original instances, at least 8\% of the customers (between three and five) are located in the cordon. In the second level, randomly selected customers of the same instances are moved into the cordon until it contains at least 35\% of them (11 customers), while demands and service times remain unchanged. Since the exemption is irrelevant when there are no charges, the experiment comprises 140 runs of the column-generation method.

\begin{figure}[htbp]
\centering
\includegraphics[width=\textwidth]{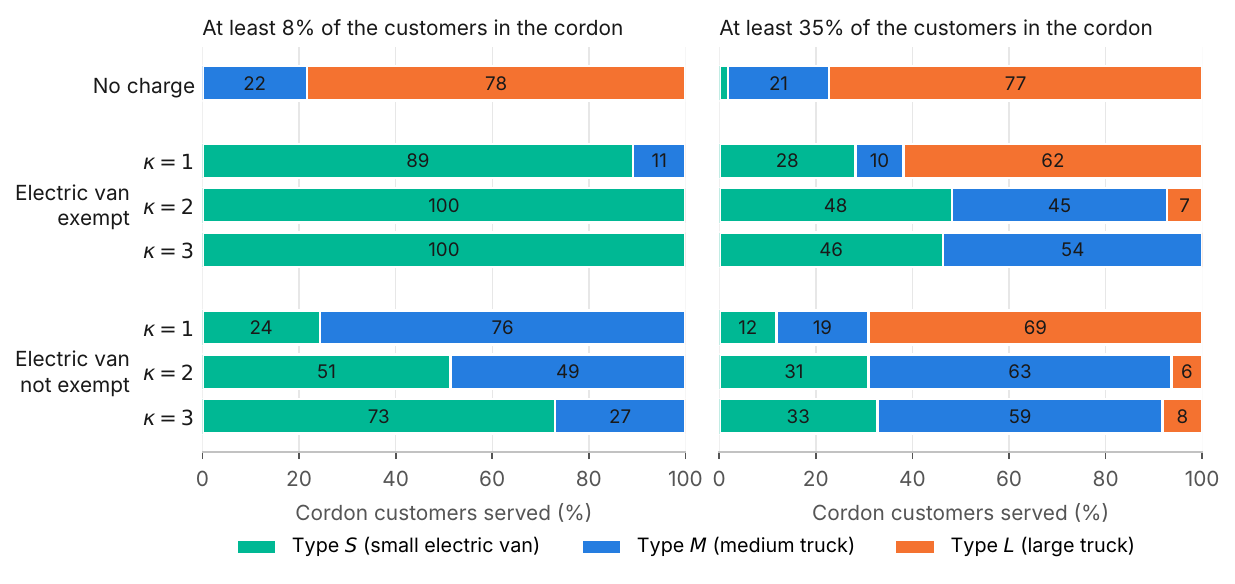}
\caption{Percentage of the cordon customers served by each vehicle type under different access charges.}\label{fig:cordon_service}
\end{figure}

Table~\ref{tab:policy} reports the average results of the best solutions found. The increase in cost is measured with respect to the solution without charges and is divided into the charges paid to the city and the additional trip tariffs caused by the changes in the routes. The table also reports the number of trucks (types $M$ and $L$) that serve customers in each area and the number of vans that serve customers in the cordon. Figure~\ref{fig:cordon_service} shows the type of vehicle that serves the customers of the cordon.

\begin{table}[htbp]
\centering
\caption{Effect of the access charges, the exemption of the electric van, and the demand in the cordon (averages over ten instances with 30 customers).}\label{tab:policy}
\scriptsize
\setlength{\tabcolsep}{2.7pt}
\begin{tabular}{lccrrrrrrrrr}
\toprule
Customers & $S$ & & & Increase & Charges & Additional & \multicolumn{2}{c}{Trucks serving} & Vans & &\\
\cmidrule(lr){8-9}
in the CC & exempt & $\kappa$ & Cost & (\%) & paid & tariffs & LEZ & CC & in CC & Trips & Distance\\
\midrule
8\% & -- & 0 & 1295.9 & 0.0 & 0.0 & 0.0 & 3.5 & 1.9 & 0.0 & 7.4 & 1278\\
 & Yes & 1 & 1420.3 & 9.6 & 61.0 & 63.4 & 1.6 & 0.1 & 1.5 & 8.2 & 1420\\
 & Yes & 2 & 1452.1 & 12.1 & 37.0 & 119.2 & 0.8 & 0.0 & 1.7 & 9.1 & 1547\\
 & Yes & 3 & 1467.1 & 13.2 & 42.0 & 129.2 & 0.7 & 0.0 & 1.8 & 9.2 & 1566\\
 & No & 1 & 1440.6 & 11.2 & 90.5 & 54.2 & 1.6 & 0.7 & 0.3 & 7.9 & 1371\\
 & No & 2 & 1523.2 & 17.6 & 139.0 & 88.3 & 1.3 & 0.4 & 0.6 & 8.2 & 1423\\
 & No & 3 & 1590.8 & 22.8 & 180.0 & 114.9 & 0.9 & 0.2 & 0.8 & 8.6 & 1485\\
\midrule
35\% & -- & 0 & 1308.8 & 0.0 & 0.0 & 0.0 & 3.6 & 3.1 & 0.1 & 7.3 & 1275\\
 & Yes & 1 & 1502.4 & 14.8 & 132.5 & 61.1 & 1.9 & 1.0 & 1.5 & 8.2 & 1434\\
 & Yes & 2 & 1605.5 & 22.7 & 158.0 & 138.7 & 1.5 & 1.0 & 1.8 & 9.4 & 1607\\
 & Yes & 3 & 1679.1 & 28.3 & 211.5 & 158.8 & 1.4 & 1.0 & 1.9 & 9.6 & 1636\\
 & No & 1 & 1532.3 & 17.1 & 179.0 & 44.5 & 2.1 & 1.4 & 0.6 & 7.8 & 1374\\
 & No & 2 & 1689.8 & 29.2 & 248.0 & 133.0 & 1.8 & 1.2 & 0.8 & 9.2 & 1559\\
 & No & 3 & 1809.1 & 38.3 & 363.0 & 137.3 & 1.7 & 1.1 & 0.9 & 9.1 & 1570\\
\bottomrule
\end{tabular}
\end{table}

The base charges are sufficient to remove most trucks from the cordon when it contains few customers. With the exemption and the original demand, the average number of trucks serving the cordon decreases from 1.9 to 0.1 at $\kappa=1$, and no truck serves it in any instance at $\kappa=2$. Higher charges mainly affect the LEZ, where the number of trucks decreases from 1.6 at $\kappa=1$ to 0.8 at $\kappa=2$ and 0.7 at $\kappa=3$. The charges paid to the city do not grow with $\kappa$ in this setting (61.0, 37.0, and 42.0) because the shipper avoids them by using the exempt vans. At $\kappa=3$, only 25\% of the increase in cost is collected by the city, and the rest corresponds to more expensive trips.

The outcome is different when the demand in the cordon is high. With 11 customers in the cordon and the exemption, the number of trucks serving it decreases from 3.1 to 1.0 at $\kappa=1$, but exactly one truck serves the cordon in all ten instances for $\kappa=1,2,3$. For $\kappa\ge 2$, both vans are used in every instance and perform about two trips each, but on average they serve less than half of the cordon customers. Therefore, tripling the charges raises the increase in cost from 14.8\% to 28.3\% without removing the last truck. The charges do change the size of this truck. The large truck serves 62\% of the cordon customers at $\kappa=1$, 7\% at $\kappa=2$, and none at $\kappa=3$, where the medium truck replaces it.

With the original demand, the exemption of the van changes the assignment of vehicles the most at the base charges, when its effect on the cost is smallest. At $\kappa=1$, the van serves 89\% of the cordon customers if it is exempt and 24\% otherwise, whereas removing the exemption increases the cost by only 1.4\% on average. The corresponding cost increases are 4.9\% at $\kappa=2$ and 8.5\% at $\kappa=3$. With high demand in the cordon, they are 2.0\%, 5.3\%, and 7.7\%, respectively. For $\kappa\ge 2$, the lower bounds prove that the optimal cost is higher without the exemption in all the instances, whereas for $\kappa=1$ this is proven in two and three of the ten instances for the low and high demand levels, respectively. The city also collects more without the exemption, and the charges paid then increase with $\kappa$ at both demand levels.

The increase in cost varies across instances, but it is positive in all of them. With the exemption and $\kappa=1$, it ranges from 6.7\% to 14.1\% with the original demand and from 13.3\% to 16.7\% with high demand. In the 120 runs with charges, the lower bound exceeds the cost of the best solution found without charges, so the increase is proven for the optimal values. With the exemption, the additional tariffs per truck that no longer serves the cordon rise from 35.2 at $\kappa=1$ to 68.0 at $\kappa=3$ with the original demand, and from 29.1 to 75.6 with high demand. Higher charges therefore make the reduction in the number of trucks less cost-effective.

The charges also increase the activity of the fleet. With the exemption, the average number of vehicle-days used rises from 4.3 without charges to 5.5 at $\kappa=3$ with the original demand, and from 4.2 to 5.4 with high demand, while the total working time increases by 20\% and 25\%, respectively. This behavior is consistent with \citet{franceschetti2017strategic}, who show that access restrictions may increase the number of vehicles on the streets. A city that evaluates an access charge should therefore consider the total number of vehicles and the distance traveled in the entire region, and not only the trucks that serve the restricted area.

These results suggest three implications for the design of access charges. First, when the electric van is exempt, moderate charges achieve most of the reduction in the number of trucks serving the cordon, and further increases mainly raise the cost of the shipper. Second, when the exempt vehicles cannot cover the demand in the cordon, charges should be accompanied by measures that expand their capacity, since higher charges alone lead to smaller trucks rather than to fewer trucks. Third, the reduction in trucks has a cost in terms of distance. With the exemption and $\kappa=3$, the total distance traveled by the fleet is 23\% higher than without charges for the low demand level and 28\% higher for the high demand level, because the smaller vehicles perform more trips. These conclusions are based on the instances considered here, with a fixed fleet of two vehicles of each type.

\subsection{Applicability of the method}\label{sec:applicability}

London is one of the cities where freight vehicles are subject to more than one access scheme. The Low Emission Zone covers most of Greater London and operates every day of the year. Since March 2021, heavy vehicles that do not meet the Euro VI standard must pay a daily charge to drive in this zone \citep{gla2021lez}. In addition, the Congestion Charge has been applied in the city center since 2003 \citep{tfl2025proposals}, and it currently amounts to \pounds 18 per day, with a reduced value for electric vans and heavy goods vehicles \citep{tfl2026cc}. In both schemes, the charge is assessed per vehicle and per day, and its amount depends on the type of vehicle. Therefore, the city provides a suitable setting for the problem studied here.

To validate the applicability of the proposed method, we developed a realistic case study that considers the distribution center of a supermarket chain, located north of London, and 60 of its stores. The case study aims to address the following questions:
\begin{itemize}
    \item Can the method solve an instance with road distances, irregular charging areas, and a larger number of vehicle types and load bands?
    \item How does the LEZ affect the transport cost and the use of the fleet when the medium trucks do not meet the emission standard?
\end{itemize}

Since we do not have access to the operational data of the company, the instance combines public information with estimated parameters. To construct it, we used the following information:
\begin{itemize}
    \item The locations of the distribution center and the stores were obtained from OpenStreetMap. The distances were computed on the road network with the routing engine of \citet{luxen2011real} and corrected through shortest paths to satisfy the triangle inequality.
    \item The cordon corresponds to the Congestion Charge zone, which contains five of the stores, and the LEZ is approximated by the boundary of Greater London, which contains 49 of them.
    \item The access charges are the values published for 2026 \citep{tfl2026lez,tfl2026cc}. The cordon charge is \pounds 18 per day, or \pounds 9 for electric trucks. In the LEZ, a Euro V truck pays \pounds 100 per day, whereas a truck that meets the Euro VI standard pays nothing.
    \item The tariffs have five load bands and were estimated from the vehicle costs reported by \citet{friedrich2022adaptive} and the load discounts of a published carrier tariff. The tariff zones are delimited by road distances of 25, 35, and 45 km.
    \item The assignment of the stores to the distribution center and their demands were assumed. The demands range from 1 to 10 pallets, with a total of 294 pallets.
\end{itemize}

Consequently, the case study illustrates the applicability of the method and does not evaluate the operations of the company. The fleet contains four vehicle-days of each of four types: small electric trucks ($SE$, 12 pallets), small diesel trucks ($SD$, 12 pallets), medium trucks ($M$, 18 pallets), and large trucks ($L$, 34 pallets). We evaluate two fleets that differ only in the emission standard of the medium trucks, which is either Euro V or Euro VI. The remaining types are not charged in the LEZ in either case.

\begin{figure}[htbp]
\centering
\includegraphics[width=0.78\textwidth]{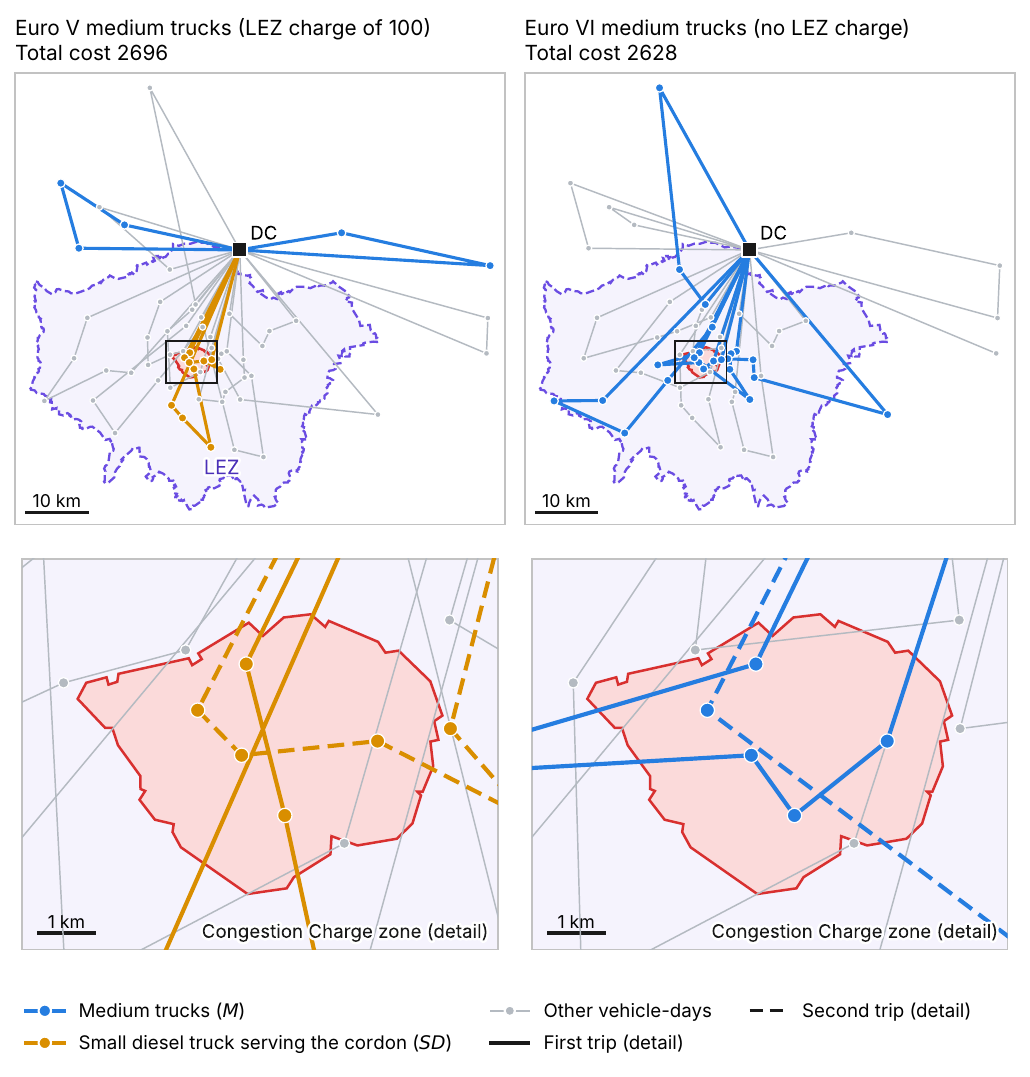}
\caption{Routes of the best solutions found for the London instance with Euro V (left) and Euro VI (right) medium trucks. The lower panels show the Congestion Charge zone and the two trips of the vehicle-day that serves it. Straight lines connect consecutive stops and do not represent the roads used, although distances are measured by road. Map data from OpenStreetMap contributors.}\label{fig:london_routes}
\end{figure}

Table~\ref{tab:london} presents the results of the case study, and Figure~\ref{fig:london_routes} shows the corresponding routes. Regarding the first question, the method solves the instance without any change in the formulation. The linear relaxation of the schedule master is certified with both fleets, and the gaps are below 2\%. The method requires 2919 seconds with the Euro V fleet, most of them in the recombination step, and 227 seconds with the Euro VI fleet. These times are compatible with a daily planning process.

\begin{table}[htbp]
\centering
\caption{Results for the London instance with 60 stores (costs in pounds).}\label{tab:london}
\footnotesize
\setlength{\tabcolsep}{4.5pt}
\begin{tabular}{lrrrrrrrrrrr}
\toprule
Medium & & Lower & Gap & Time & Charges & Vehicle- & & \multicolumn{4}{c}{Customers served}\\
\cmidrule(l){9-12}
trucks & Cost & bound & (\%) & (s) & paid & days & Trips & $SE$ & $SD$ & $M$ & $L$\\
\midrule
Euro V & 2696 & 2650 & 1.7 & 2919 & 18 & 9 & 15 & 0 & 24 & 5 & 31\\
Euro VI & 2628 & 2585 & 1.6 & 227 & 18 & 10 & 15 & 0 & 10 & 23 & 27\\
\bottomrule
\end{tabular}
\end{table}

Regarding the second question, the results show that the LEZ increases the transport cost even though its charge is not paid with either fleet. The best solution found with the Euro V fleet costs 2.6\% more than that of the Euro VI fleet. Moreover, the lower bound with the Euro V fleet (2650) exceeds the cost of the solution found with the Euro VI fleet (2628), which proves that the optimal cost is higher with the Euro V fleet. According to the bounds, this increase is between 0.8\% and 4.3\%.

This increase is explained by the change in the vehicles used. With the Euro VI fleet, the four medium trucks serve 23 stores, 20 of them inside the LEZ. In contrast, with the Euro V fleet, a single medium truck is used, and it serves only five stores located outside the zone. Most of the remaining stores are transferred to small diesel trucks, which are more expensive per pallet. Large trucks have the lowest tariff per pallet when they are full, but five stores with the average demand occupy only 72\% of their capacity, so they cannot replace the medium trucks efficiently in every trip. The total distance is almost the same in both solutions (1407 and 1398 km), which confirms that the difference in cost comes from the vehicle types and not from longer routes.

The case study also illustrates the effect of assessing the cordon charge once per day. With both fleets, a single vehicle-day serves the five stores of the cordon in two trips and pays the charge only once. This vehicle is a small diesel truck with the Euro V fleet and a medium truck with the Euro VI fleet. On the other hand, the small electric trucks are not used, since their tariffs are assumed to be 10\% higher than those of the small diesel trucks on every trip, whereas the reduction of \pounds 9 in the cordon charge applies only once per day.

From a managerial perspective, these results indicate that the effect of a low-emission zone should not be measured only through the charges paid, because a shipper may avoid them by using more expensive vehicles. In this case study, replacing the Euro V trucks saves \pounds 68 per day according to the best solutions found, and between \pounds 22 and \pounds 111 according to the bounds. The supermarket chain, as the shipper, can use this saving as a reference to negotiate the renewal of the vehicles with the LSP, and the city can use the same analysis to anticipate how freight transport will respond to a stricter emission standard.

\FloatBarrier

\section{Conclusions}\label{sec:conclusion}

This paper studied a multi-trip vehicle routing problem with a heterogeneous fleet from the perspective of a shipper that uses a dedicated fleet operated by an LSP. Each trip is priced by a zone--load tariff that depends on the vehicle type, and each vehicle-day pays, at most once, the charge of every restricted area that it serves. Consequently, the cost depends on how customers are grouped into trips and on how trips are grouped into vehicle-days. We proposed an arc-based formulation, a route-pool formulation, and a column-generation method whose columns are complete vehicle-days, which provides lower bounds and recovers integer solutions by reassigning the generated routes.

The computational experiments show that the method obtains solutions of high quality. It found solutions of optimal value in all the instances with 15 customers, and its average gaps were at most 2.0\% with up to 45 customers and 3.9\% with 60 customers. It also found better solutions than the arc-based formulation in all the instances with 30 and 45 customers. With 45 customers, the solutions of the arc-based formulation were 23.1\% more expensive on average after one hour. The mixed fleet was also relevant, since replacing it with a homogeneous fleet of similar capacity increased the cost by 7.4\% on average.

The analysis of the access charges provides insights for cities. When electric vans are exempt and few customers are located in the cordon, the base charges reduce the average number of trucks serving it from 1.9 to 0.1, and higher charges mainly raise the cost of the shipper. When the demand in the cordon is high, tripling the charges raises the increase in cost from 14.8\% to 28.3\% without removing the last truck from the cordon. In this case, charges should be accompanied by measures that expand the capacity of the exempt vehicles. The charges also increase the number of vehicles used and the distance traveled, so their effect should be evaluated in the entire region.

The case study in London, with 60 stores, road distances, and published access charges, shows that the method can be applied to realistic settings, with gaps below 2\%. The best solution found for the fleet with Euro V medium trucks was 2.6\% more expensive than that for the Euro VI fleet, although the charge of the low-emission zone was not paid in either case. Therefore, the effect of these zones should not be measured only through the charges collected. Since the demands and tariffs of this case study were constructed, these percentages should not be generalized to other settings.

Future research could integrate route generation within the pricing problem, for example through resource-constrained shortest paths, since the largest gaps were obtained in the instances with the largest route pools. The method could also be embedded in a branch-and-price scheme to obtain proven integer optima. From a modeling perspective, extensions could consider time-dependent access charges, time windows, and the choice of the fleet composition.

\section*{Disclosure statement}

No potential conflict of interest was reported by the authors.

\section*{Funding}

This research did not receive any funding, grant or other support.

\section*{Data availability statement}

The data and code supporting this study's findings are available upon reasonable request.

\bibliographystyle{elsarticle-harv}
\bibliography{Referencias}

\end{document}